\documentclass[11pt]{article}
\usepackage[T1]{fontenc}
\usepackage[utf8]{inputenc}
\usepackage{lmodern,amsmath,amssymb,amsthm,mathtools}
\usepackage[margin=1in]{geometry}
\usepackage{authblk,microtype,enumitem,xurl}
\usepackage[colorlinks=true,linkcolor=blue,citecolor=blue,urlcolor=blue]{hyperref}
\hypersetup{pdftitle={Invariant convex sets for operators without non-trivial invariant subspaces},pdfauthor={Catalin Badea, Francisco Calderaro, Waleed Noor, Lua Viana Reis}}
\newtheorem{theorem}{Theorem}[section]
\newtheorem{proposition}[theorem]{Proposition}
\newtheorem{lemma}[theorem]{Lemma}
\newtheorem{corollary}[theorem]{Corollary}
\newtheorem{maintheorem}{Theorem}

\newtheorem{maincor}{Corollary}

\theoremstyle{definition}
\newtheorem{definition}[theorem]{Definition}
\newtheorem{remark}[theorem]{Remark}

\newcommand{\CC}{\mathbb C}
\newcommand{\RR}{\mathbb R}
\newcommand{\FF}{\mathbb F}
\newcommand{\NN}{\mathbb N}
\newcommand{\ZZ}{\mathbb Z}
\newcommand{\DD}{\mathbb D}
\newcommand{\BB}{\mathcal B}
\newcommand{\II}{\mathcal I}
\newcommand{\cO}{\mathcal O}
\newcommand{\Ltriv}{\mathcal L_{\mathrm{triv}}}
\newcommand{\Qtriv}{\mathcal Q_{\mathrm{triv}}}
\newcommand{\Ctriv}{\mathcal C_{\mathrm{triv}}}
\newcommand{\SA}{\mathcal{SA}}
\newcommand{\rl}{\mathrm r}
\newcommand{\norm}[1]{\lVert#1\rVert}
\newcommand{\ip}[2]{\langle#1,#2\rangle}
\DeclareMathOperator{\Lat}{Lat}
\DeclareMathOperator{\re}{Re}
\DeclareMathOperator{\im}{Im}
\DeclareMathOperator{\conv}{conv}
\numberwithin{equation}{section}
\allowdisplaybreaks
\setlist[enumerate]{itemsep=2pt,topsep=4pt}
\setlist[itemize]{itemsep=2pt,topsep=4pt}
\title{Invariant convex sets for operators\\ without non-trivial invariant subspaces}
\author[1]{Catalin Badea}
\author[2]{Francisco Calderaro}
\author[2]{Waleed Noor}
\author[3]{Lua Viana Reis}
\affil[1]{Department of Mathematics and Statistics, University of Reading,
United Kingdom, and UMR 8524 -- Laboratoire Paul Painlev\'e,
Universit\'e de Lille, France\\
\texttt{c.badea@reading.ac.uk} \quad \texttt{cbadea@univ-lille.fr}}
\affil[2]{IMECC, Universidade Estadual de Campinas, Campinas, SP,
Brazil\\
\texttt{francisco.calderaro027@gmail.com} \quad
\texttt{waleed@unicamp.br}}
\affil[3]{Mathematical Institute, University of Bonn, Germany\\
\texttt{viana@math.uni-bonn.de}}
\date{}
\begin{document}
\maketitle

\begin{abstract}
If the spectrum of an operator lies outside the closed unit disc and
in one of the two open half-planes bounded by the real axis, then the
closed convex hull of each of its orbits is a linear subspace. In
particular, for every operator $B$ on a complex Banach space and every
$c>r(B)+1$, where $r(B)$ is the spectral radius of $B$, the non-empty
closed invariant convex sets of $B+icI$ are the closed invariant
subspaces of $B$; thus the invariant subspace problem can be stated in
terms of convex sets. This argument, based on Pringsheim's theorem,
fails on the unit circle. Combining Poisson averages of orbits with
Markov's inequality for polynomials, we show that if $Q$ has no
non-trivial closed invariant subspace and
$\liminf_{d\to\infty}d^2\norm{Q^d}^{1/d}=0$, then $\lambda(I+wQ)$ has no
non-trivial closed invariant convex set for every non-real $\lambda$
with $|\lambda|\ge1$ and every $w\ne0$. Such quasinilpotent operators $Q$ can be constructed using the
coupled-block construction; for real towers and real $w$ this range of
$\lambda$ is sharp. On the unit circle we determine the closed convex
hulls of the orbits.
\end{abstract}



\section{Introduction and main results}\label{sec:intro}

\subsection{Four kinds of invariant sets}

Let $H$ be a separable infinite-dimensional Hilbert space, real or
complex, and let $S$ be a bounded linear operator on $H$. A set
$F\subset H$ is \emph{invariant} under $S$ if $S(F)\subset F$, and a
non-void closed invariant set is \emph{non-trivial} if it is different from 
$\{0\}$ and $H$. We consider four kinds of closed
invariant sets: closed subspaces, closed convex sets, weakly closed
sets and closed sets. Since closed convex sets are weakly closed,
\[
 \text{closed subspaces}\ \subset\ \text{closed convex sets}\ \subset\
 \text{weakly closed sets}\ \subset\ \text{closed sets}.
\]
For $x\in H$, the smallest invariant set of each kind which contains
$x$ is, respectively, the closed linear span, the closed convex hull,
the weak closure and the norm closure of the \emph{orbit}
\[
 \cO_S(x)=\{S^nx:n\ge0\}.
\]
Hence $S$ has no non-trivial closed invariant set of the respective
kind if and only if every non-zero vector is \emph{cyclic},
\emph{convex-cyclic}~\cite{Rez13,BBF16,FM17} (the convex hull of its
orbit is dense), \emph{weakly hypercyclic}~\cite{CS04} (its orbit is
weakly dense), or \emph{hypercyclic} (its orbit is dense). Convexity
always refers to real convex combinations, also on complex spaces.

The invariant subspace problem asks whether every operator on a
separable infinite-dimensional complex Hilbert space has a non-trivial
closed invariant subspace, and the invariant subset problem asks the
same question for closed invariant subsets. A counterexample is an
operator with the first, respectively the last, of the properties
above. On the space $\ell^1$, Read~\cite{Read88} constructed an
operator for which every non-zero vector is hypercyclic. This gives a
counterexample to the invariant subset problem, and hence to the three
other problems, on a Banach space.

On Hilbert space, an example by Claude (Anthropic) of an operator on
a separable complex Hilbert space for which every non-zero vector is
cyclic has recently been given in~\cite{CL}. See also~\cite{Exp} for
an exposition of the construction and the fact that the operator can
be taken quasinilpotent, and~\cite{Badea}, where the construction is
carried out on real Hilbert spaces. A solution of the invariant subset
problem has been obtained independently by the first and fourth
authors in conversations with several LLMs; a Lean formalisation of the
counterexample from Claude (Anthropic) is now available~\cite{Reis}. A human-digested and 
human-written proof of the construction by the present four authors
will be released soon.

In this paper we study the intermediate problem: operators without
non-trivial closed invariant convex sets, the second kind of sets in
the list above. 
We believe that the methods developed in this paper merit publication independently of the construction 
of a Hilbert space operator with no non-trivial closed invariant subset.
Our operators have the form
\[
 \lambda(I+wQ)\qquad(\lambda,w\ \text{scalars}),
\]
where $Q$ is a quasinilpotent operator without non-trivial closed
invariant subspaces. Away from the unit circle the convex problem
reduces to the subspace problem (Theorem~\ref{thm:A}); in particular,
the invariant subspace problem can be stated in terms of convex sets
(Corollary~\ref{cor:affine}). The argument, based on Pringsheim's
theorem, fails on the unit circle. There we combine Poisson averages
of orbits with Markov's inequality (Theorem~\ref{thm:B}), and we apply
the result to the quasinilpotent operators of the coupled-block
construction (Theorem~\ref{thm:C}).

\emph{The role of the unit circle.} If the spectral radius of $S$ is
less than one, then every non-zero orbit of $S$ is bounded, and its
closed convex hull is a non-trivial closed invariant convex set. Every
component of the spectrum of a hypercyclic operator meets the unit
circle (Kitai~\cite{Kitai}), and the same holds for weakly hypercyclic
operators (Dilworth and Troitsky~\cite[Theorem~3]{DT03}). Since the spectrum of $\lambda(I+wQ)$ is
$\{\lambda\}$, the convex property requires $|\lambda|\ge1$, and the
two stronger properties require $|\lambda|=1$. The cases
$|\lambda|>1$ and $|\lambda|=1$ require different methods. 
We also note that M\"uller~\cite{Muller} studied the existence of non-trivial closed invariant cones for linear operators. 

\subsection{Notation}

Operators are bounded and linear, $I$ denotes the identity operator,
and, unless the contrary is stated, subspaces are closed linear
subspaces. We write $\BB(X)$ for the algebra of operators on a Banach
space $X$, $X^*$ for its dual, and $\ip u{x^*}=x^*(u)$ for $u\in X$
and $x^*\in X^*$; on a Hilbert space this is the inner product, which
is linear in the first variable. For $S\in\BB(X)$ the adjoint operator
$S^*\in\BB(X^*)$ is defined by $\ip u{S^*x^*}=\ip{Su}{x^*}$. On a
Hilbert space $H$ the same symbol denotes the Hilbert space adjoint,
defined by $\ip u{S^*v}=\ip{Su}v$ for $u,v\in H$; it corresponds to the
Banach space adjoint under the conjugate-linear Riesz identification
of $H^*$ with $H$. On a complex space every continuous real-linear
functional $f$ has the form $\re x^*$ for a unique $x^*\in X^*$, namely
$x^*(u)=f(u)-if(iu)$. The lattice of invariant subspaces of
$S\in\BB(X)$ is $\Lat(S)$. We write
\[
 \Ltriv(X)=\{S\in\BB(X):\Lat(S)=\{\{0\},X\}\},
\]
and $\Ctriv(X)$ for the set of the operators on $X$ which have no
non-trivial closed invariant convex set. The spectrum of $S$ is
$\sigma(S)$, and $r(S)$ is its spectral radius; for an operator on a
real space both refer to the complexification. An operator $S$ is
\emph{quasinilpotent} if $r(S)=0$, that is, if $\norm{S^n}^{1/n}\to0$.
We write $\DD=\{z\in\CC:|z|<1\}$, and $\overline\DD$ for its closure.
For $E\subset\CC$ we put $\widetilde E=\{\overline z:z\in E\}$, and,
if $0\notin E$, $E^{-1}=\{1/z:z\in E\}$.

\emph{Complexification and restriction of scalars.} For a real Banach
space $Y$ we let $Y_\CC=Y\oplus iY$, with the norm
$\norm{x+iy}=\sup_\theta\norm{x\cos\theta+y\sin\theta}$, and for
$T\in\BB(Y)$ we put $T_\CC(x+iy)=Tx+iTy$; then
$\norm{T_\CC}=\norm T$. If $Y$ is a Hilbert space, $Y_\CC$ carries the
Hilbert space norm $\norm{x+iy}^2=\norm x^2+\norm y^2$, which is
equivalent. Conversely, if $H$ is a complex Hilbert space of the form
$H=H_\RR\oplus iH_\RR$ for a real Hilbert space $H_\RR$, and $T$ maps
$H_\RR$ into itself, we write $T_\RR$ for the restriction of $T$ to
$H_\RR$; then $T=(T_\RR)_\CC$. For a complex space $X$ we write $X_\rl$
for $X$ regarded as a real space, and $S_\rl$ for an operator $S$ on
$X$ regarded as an operator on $X_\rl$. We write $\Qtriv(Y)$ for the
set of quasinilpotent operators $T$ on a real or complex Hilbert space
$Y$ such that $\Lat(T_\CC)$ is trivial, where $T_\CC=T$ if $Y$ is
complex.

\subsection{Convex sets away from the unit circle}

Our first result concerns an arbitrary operator on a Banach space.

\begin{maintheorem}[Convex sets away from the unit circle]\label{thm:A}
Let $A$ be an operator on a Banach space $X$ over $\FF=\RR$ or $\CC$
such that $\sigma(A)\cap\overline\DD=\emptyset$. Assume that
\begin{enumerate}[label={(A$_\RR$)},leftmargin=3.2em]
\item if $\FF=\RR$, then $\sigma(A)\cap[1,\infty)=\emptyset$;
\end{enumerate}
\begin{enumerate}[label={(A$_\CC$)},leftmargin=3.2em]
\item if $\FF=\CC$, then $\sigma(A)^{-1}\subset K$ for a compact set
 $K\subset\DD$ such that $K\cap\widetilde K=\emptyset$ and
 $\CC\setminus(K\cup\widetilde K)$ is connected.
\end{enumerate}
Then the following hold.
\begin{enumerate}[label=\textup{(\alph*)}]
\item For every $x\in X$, the closed convex hull of the orbit of $x$
 is the closed linear span of this orbit. In particular, every cyclic
 vector of $A$ is convex-cyclic.
\item The non-empty closed convex sets which are invariant under $A$
 are exactly the closed invariant subspaces of $A$.
\end{enumerate}
\end{maintheorem}

\noindent We now discuss the hypotheses of the theorem and the significance of the result.

\emph{The hypothesis} (A$_\CC$). This is the condition used in the
proof. It implies $\sigma(A)\cap\overline\DD=\emptyset$, since
$\sigma(A)^{-1}\subset K\subset\DD$; so this assumption is needed only
in the real case. The generating function of an orbit is holomorphic off
$\sigma(A)^{-1}$, and its reflection in the real axis is holomorphic
off $\widetilde{\sigma(A)^{-1}}$; condition (A$_\CC$) allows us to
combine the two functions on the connected set
$\CC\setminus(K\cup\widetilde K)$ (Section~\ref{sec:pringsheim}). Two
special cases are easy to check.
\begin{enumerate}[label=\textup{(\roman*)}]
\item \emph{Half-planes.} If $\sigma(A)\cap\overline\DD=\emptyset$ and
 $\sigma(A)$ lies in one of the two open half-planes bounded by the
 real axis, then (A$_\CC$) holds, with $K$ the closed convex hull of
 $\sigma(A)^{-1}$ (Lemma~\ref{lem:half-plane}).
\item \emph{Finite spectrum.} Let
 $\sigma(A)=\{\lambda_1,\dots,\lambda_n\}$. Since
 $\overline{1/\lambda}=1/\overline\lambda$, the set
 $K=\sigma(A)^{-1}$ satisfies
 \[
  K\cap\widetilde K=\emptyset\iff
  \lambda_j\ne\overline{\lambda_k}\quad\text{for all }j,k ;
 \]
 for $j=k$ this excludes real spectral values. The complement of the
 finite set $K\cup\widetilde K$ is connected, and $K\subset\DD$ if and
 only if $|\lambda_j|>1$ for all $j$. Conversely, if (A$_\CC$) holds
 for some $K$, then $\sigma(A)^{-1}\subset K$ and
 $\widetilde{\sigma(A)^{-1}}\subset\widetilde K$ are disjoint. Thus,
 for a finite spectrum, (A$_\CC$) holds if and only if $|\lambda_j|>1$
 and $\lambda_j\ne\overline{\lambda_k}$ for all $j,k$.
\end{enumerate}
For instance, $\sigma(A)=\{2i,-3i\}$ is allowed by (ii), but not by
(i). The example $A=\mathrm{diag}(2i,-2i)$ on $\CC^2$, which leaves
invariant the real subspace $\{(a,\overline a):a\in\CC\}$, shows that
the condition $K\cap\widetilde K=\emptyset$ cannot be dropped. The
connectedness of $\CC\setminus(K\cup\widetilde K)$ cannot be dropped
either, even when $\sigma(A)\cap\widetilde{\sigma(A)}=\emptyset$
(Remark~\ref{rem:annulus}).

\emph{Finite dimensions.} In finite dimensions the hypotheses of Theorem~\ref{thm:A} are also
necessary. A real square matrix leaves invariant a non-empty convex
set which is not a linear subspace if and only if it has an eigenvalue
$\mu$ with $\mu\ge0$ or $|\mu|\le1$ (Elsner~\cite[Theorem~1]{Els82}).
Elsner's theorem concerns convex sets which need not be closed; since
in finite dimensions the closure of a convex set which is not a
linear subspace is not a linear subspace either~\cite{Els82}, it also
describes the closed invariant convex sets.
A complex $n\times n$ matrix has all its non-empty closed invariant
convex sets equal to subspaces if and only if its eigenvalues
$\lambda_1,\dots,\lambda_n$ lie outside $\overline\DD\cup\RR$ and
satisfy $\lambda_j\ne\overline{\lambda_k}$ for all $j,k$ (Feldman and
McGuire~\cite[Theorem~1.3]{FM17}); by (ii), this is condition
(A$_\CC$). Theorem~\ref{thm:A} thus extends the sufficiency parts of
these results to operators on Banach spaces. For multiplication
operators on real function spaces, Feldman and McGuire~\cite{FM15}
obtained such results by approximation by convex polynomials;
Theorem~\ref{thm:A} also yields an operator-norm version of its own
conclusion (Corollary~\ref{cor:norm}).

\emph{Special cases.} Two special cases deserve to be stated separately
(Corollaries~\ref{cor:translate} and~\ref{cor:affine}). First, let $Q$
be a quasinilpotent operator with $\Lat(Q)=\{\{0\},X\}$ on a complex
Banach space $X$, and let $\lambda$ be non-real with $|\lambda|>1$.
Then $\lambda I+Q$ has no non-trivial closed invariant convex set,
although $\norm{(\lambda I+Q)^nx}\to\infty$ for every $x\ne0$. On a real
space the same holds for real $\lambda<-1$. Secondly, let $B$ be an
operator on a complex Banach space, and let $c>r(B)+1$. Then the
non-empty closed invariant convex sets of $B+icI$ are exactly the
closed invariant subspaces of $B$. Thus the invariant subspace problem
for $B$ is equivalent to the question whether the translate $B+icI$
has a closed invariant convex set other than $\emptyset$, $\{0\}$ and
the whole space.

\emph{About the proof.} Theorem~\ref{thm:A} rests on a statement about continuous real-linear
functionals which are bounded above on an orbit
(Theorem~\ref{thm:half-bounded}). Its proof uses Pringsheim's theorem
on power series with non-negative coefficients, also known as the
Vivanti--Pringsheim theorem. This theorem is a basic tool in the
spectral theory of positive operators and positive
$C_0$-semigroups; here it is applied to the generating functions of
orbits. Part of Theorem~\ref{thm:half-bounded} does not need the
hypothesis $\sigma(A)\cap\overline\DD=\emptyset$: it shows that the
closed convex \emph{cone} generated by an orbit is its closed linear
span. This leads to a result on closed invariant sets $F$ with
$F+F\subset F$: if $Q$ is quasinilpotent with trivial lattice, then
$\lambda I+Q$ has no non-trivial closed invariant set of this kind for
every non-real $\lambda$, also inside the unit disc
(Theorem~\ref{thm:additive}).

\subsection{The unit circle}

When $|\lambda|=1$ the method fails: the point $1/\lambda$, the only
possible singularity of the generating function
$z\mapsto\sum_n\ip{(\lambda(I+Q))^nx}{x^*}z^n$, lies on the circle of
convergence, and Pringsheim's theorem gives no information there. We replace it by an analytic statement
about operators which are approximable by nilpotent operators at a
sufficiently fast rate. An operator $T$ on a Banach space $X$ is
\emph{super-fast approximable by nilpotents}, $T\in\SA(X)$, if there
are nilpotent operators $N_j$ with $N_j^{d_j}=0$ and numbers
$\ell_j>0$ such that
\[
 \ell_je^{M\ell_j}\norm{T-N_j}\le1\quad(j\ge1)\qquad\text{and}\qquad
 \ell_j/d_j^{\,2}\to\infty,
\]
where $M\ge\sup_j\max\{\norm T,\norm{N_j}\}$
(Definition~\ref{def:SA}). A simpler condition, which involves only
the powers of $T$, is
\begin{equation}\label{eq:star}
 \liminf_{d\to\infty}d^{\,2}\norm{T^d}^{1/d}=0 .
 \tag{$\ast$}
\end{equation}
Every $T\in\SA(X)$ satisfies \eqref{eq:star}, but not
conversely (Lemma~\ref{lem:star}).

\begin{maintheorem}[Entire functions along half-lines]\label{thm:B}
Let $X$ be a Banach space over $\FF=\RR$ or $\CC$ with $\dim X\ge2$,
and let $T\in\BB(X)$ satisfy $\Lat(T)=\{\{0\},X\}$. Assume that
$T\in\SA(X)$, or that $T$ satisfies \eqref{eq:star}. Then $T$ is
quasinilpotent, and for all non-zero $x\in X$ and $x^*\in X^*$ the
entire function
\[
 F_{x,x^*}(z)=\sum_{k\ge0}\frac{\ip{T^kx}{x^*}}{k!}\,z^k
 \qquad(z\in\CC)
\]
is unbounded on every closed half-line $\{z_0+t\omega:t\ge0\}$ in
$\FF$, where $z_0,\omega\in\FF$ and $|\omega|=1$. For $z\in\FF$ we have
$F_{x,x^*}(z)=\ip{e^{zT}x}{x^*}$; if $\FF=\RR$, the half-lines are
half-lines in $\RR$.
\end{maintheorem}

The two consequences for convex sets concern complex and real scalars.

\begin{maincor}[Complex scalars]\label{cor:B1}
Let $X$ and $T$ be as in Theorem~\textup{\ref{thm:B}}, with $X$
complex. Let $\lambda\in\CC\setminus\RR$ with $|\lambda|\ge1$, and let
$w\in\CC\setminus\{0\}$. Then $S=\lambda(I+wT)$ has no non-trivial
closed invariant convex set; equivalently,
$\sup_n\re\ip{S^nx}{x^*}=+\infty$ for all non-zero $x\in X$ and
$x^*\in X^*$. If $X$ is reflexive, for instance a Hilbert space, the
same holds for $S^*$.
\end{maincor}

\begin{maincor}[Real scalars]\label{cor:B2}
Let $X$ and $T$ be as in Theorem~\textup{\ref{thm:B}}, with $X$ real.
For every $\rho\ge1$ and every $w\in\RR\setminus\{0\}$, the operator
$-\rho(I+wT)$ has no non-trivial closed invariant convex set.
\end{maincor}

For $|\lambda|>1$ in Corollary~\ref{cor:B1} and $\rho>1$ in
Corollary~\ref{cor:B2}, the conclusions hold for every quasinilpotent
operator with trivial lattice, by Theorem~\ref{thm:A}. Theorem~\ref{thm:B}
is needed only on the unit circle, that is, for $\lambda=e^{i\theta}$
with $\theta\in\RR\setminus\pi\ZZ$ and for $\rho=1$. Positive real
scalars are not covered by our methods (Remark~\ref{rem:angles} and
Section~\ref{sec:real-scalars}).

On the unit circle the argument gives more: it determines the closed
convex hulls of the orbits, without any assumption on the lattice of
$T$. If $T\in\SA(X)$ or $T$ satisfies \eqref{eq:star}, $w\ne0$, and
$\lambda\in\CC\setminus\RR$ with $|\lambda|=1$ (or $\lambda=-1$ if
$\FF=\RR$), then $S=\lambda(I+wT)$ satisfies
\[
 \overline{\conv}\,\{S^nx:n\ge0\}
 =D_\lambda x+\overline{\operatorname{span}}\,\{T^kx:k\ge1\}
 \qquad(x\in X),
\]
where $D_\lambda$ is the closed convex hull of $\{\lambda^n:n\ge0\}$
(Theorem~\ref{thm:hull}). With a trivial lattice the second summand
is $X$ for $x\ne0$, and Corollaries~\ref{cor:B1} and~\ref{cor:B2}
follow again on the unit circle.

Operators as in Theorem~\ref{thm:B} come from the coupled-block
construction used in the recent counter-example to the invariant subspace problem. A \emph{tower} consists of three kinds of data:
finite-dimensional complex Hilbert spaces $K_n$, $n\ge0$, with
$\dim K_0\ge1$, where for $n\ge1$ the space $K_n$ is the orthogonal
sum of $D_n\ge3$ copies of $K_{n-1}$; cyclic nilpotent operators $t_n$
on $K_n$ of norm at most one; and positive numbers
$\tau_n,\mu_n,\Gamma_n$. These satisfy the conditions
\textup{(T1)}--\textup{(T4)} recalled in Definition~\ref{def:tower}.
The numbers $\tau_n$ bound the perturbations made at the successive
levels. With a tower come a
Hilbert space $H$, the \emph{limit space}, and an operator $T$ on $H$,
the \emph{limit operator}, which has no non-trivial closed invariant
subspace (Theorem~\ref{thm:tower}). If the tower is real, in the sense
of Definition~\ref{def:tower}, then $H=H_\RR\oplus iH_\RR$ for a real
Hilbert space $H_\RR$, and $T$ maps $H_\RR$ into itself. Let $d_n=\dim K_n$. We use the following
condition:
\begin{enumerate}[label=\textup{(T6)},leftmargin=3.2em]
\item \emph{Super-decay.} $\tau_{n+1}\le\exp(-2n\,d_n^{\,2})$ for every
 $n\ge1$.
\end{enumerate}
This is an upper bound for $\tau_{n+1}$ in terms of the levels up to
$n$. We show in Lemma~\ref{lem:construction} that such a bound can be
imposed in the inductive construction of a tower. Hence towers with
\textup{(T6)} exist, real or not, and they can start from any block of
norm less than one.

\begin{maintheorem}[Towers with super-decay]\label{thm:C}
Let $T$ be the limit operator, on the limit space $H$, of a tower
satisfying \textup{(T6)}.
\begin{enumerate}[label=\textup{(\alph*)}]
\item $T\in\SA(H)$ and $\Lat(T)=\{\{0\},H\}$. Consequently, for every
 $\lambda\in\CC\setminus\RR$ with $|\lambda|\ge1$ and every
 $w\in\CC\setminus\{0\}$, neither $\lambda(I+wT)$ nor its adjoint has
 a non-trivial closed invariant convex set.
\item If the tower is real, then
 $T_\RR\in\SA(H_\RR)\cap\Qtriv(H_\RR)$, and $-\rho(I+wT_\RR)$ has no
 non-trivial closed invariant convex set for $\rho\ge1$ and
 $w\in\RR\setminus\{0\}$. Moreover, for $w\in\RR\setminus\{0\}$ and
 $\lambda\in\CC$, the operator $\lambda(I+wT)$ has no non-trivial
 closed invariant convex set if and only if $\lambda\notin\RR$ and
 $|\lambda|\ge1$.
\end{enumerate}
\end{maintheorem}

The last assertion shows that, for real towers and real $w$, the
range of $\lambda$ in Corollary~\ref{cor:B1} cannot be enlarged. For non-real $w$, or for other operators, real values of
$\lambda$ are not excluded. For instance, if $T\in\SA(H)$ and the
realification $T_\rl$ has trivial lattice, then the values
$\lambda\le-1$ are allowed for real $w\ne0$
(Proposition~\ref{prop:negative}); such operators are obtained from
towers with a non-real phase. Operators with trivial lattice which
satisfy \eqref{eq:star}, on real or complex Hilbert spaces and within
any prescribed distance of an amplified nilpotent matrix, are also
provided directly by~\cite[Theorem~A]{Badea} (Remark~\ref{rem:near}).

\emph{The idea of the proof.} Suppose that $S=\lambda(I+T)$, with
$\lambda=\rho e^{i\theta}$, has a non-trivial closed invariant convex
set. By the Hahn--Banach theorem there are non-zero vectors $x$,
$x^*$ and a constant $C$ with $\re\ip{S^nx}{x^*}\le C$ for all $n$.
With $b_n=\ip{(I+T)^nx}{x^*}$ this gives $\re(e^{in\theta}b_n)\le C$,
and we may take $C\ge0$. We average the non-negative numbers
$u_n=C-\re(e^{in\theta}b_n)$ with the Poisson weights
$\pi_n(t)=e^{-t}t^n/n!$, with and without the phases $e^{-in\theta}$.
The averages of the orbit produce the operators $e^{tT}$. Since
$e^{zT}$ grows subexponentially, all the terms except $F_{x,x^*}(t)$ and
the constant $C$ carry factors which decay exponentially in $t$ when
$\theta\notin\pi\ZZ$, and
\[
 \sum_n\pi_n(t)u_n=C+o(1),\qquad
 \sum_n\pi_n(t)e^{-in\theta}u_n=-\tfrac12F_{x,x^*}(t)+o(1)
 \qquad(t\to\infty).
\]
As $u_n\ge0$, the modulus of the second sum is at most the first.
Hence $F_{x,x^*}$ is bounded on $[0,\infty)$ (Lemma~\ref{lem:poisson}),
contrary to Theorem~\ref{thm:B}. To prove Theorem~\ref{thm:B}, we
compare $F_{x,x^*}$ on the interval $[0,\ell_j]$ with the polynomial
$t\mapsto\ip{e^{tN_j}x}{x^*}$, of degree less than $d_j$. Markov's
inequality for polynomials then shows that the derivatives at $0$ of
these polynomials tend to zero. In the limit, $\ip{T^kx}{x^*}=0$ for
every $k\ge1$, which contradicts the triviality of the lattice of $T$
(Proposition~\ref{prop:markov}). Thus Poisson averages replace
Pringsheim's theorem on the circle of convergence. When $|\lambda|>1$,
Pringsheim's theorem forces the offending matrix coefficients to
vanish outright; when $|\lambda|=1$, the averages only give
boundedness of $F_{x,x^*}$ on a half-line, and super-fast approximation
converts this into vanishing. Under \eqref{eq:star} one compares
$F_{x,x^*}$ instead with its Taylor polynomials of degree less than $d$
on intervals of length much larger than $d^2$
(Proposition~\ref{prop:markov-star}). For towers, the nilpotent
operators $N_j$ are the amplifications of the blocks $t_j$, and (T6)
gives the required rate.

\subsection{Organisation}

Section~\ref{sec:basic} collects elementary facts on invariant convex
sets. Section~\ref{sec:pringsheim} proves Theorem~\ref{thm:A}, its
operator-norm version, and the result on closed invariant sets which
are stable under addition. Section~\ref{sec:poisson} contains the
Poisson averaging and the Markov inequality argument; it proves
Theorem~\ref{thm:B} and its corollaries, and determines the closed
convex hulls of the orbits on the unit circle.
Section~\ref{sec:towers} recalls the axioms of towers and the
construction of towers, and proves Theorem~\ref{thm:C}.
Section~\ref{sec:beyond} discusses weakly closed invariant sets, in
terms of intersections of two and three half-spaces, and real
scalars.

The towers are those of the coupled-block construction of~\cite{CL},
in the form given in~\cite{Exp} for complex blocks and
in~\cite{Badea} for real blocks. From these works we use the tower
theorem, the perturbation step which produces the blocks level by
level, and the construction of towers from the step. The axioms and
the statements which we use are recalled in Section~\ref{sec:towers}.
Otherwise only classical facts are used: the Hahn--Banach theorem,
Pringsheim's theorem on power series (proved in
Lemma~\ref{lem:pringsheim}), and Markov's inequality for polynomials.

\section{Invariant convex sets and half-spaces}\label{sec:basic}

Throughout this section $X$ is a Banach space over $\FF=\RR$ or $\CC$
and $S\in\BB(X)$. On a real space the real parts below are omitted.
The equivalence of (ii) and (iii) in the next lemma, for a single
vector $x$, is the Hahn--Banach characterisation of convex-cyclic
vectors of Berm\'udez, Bonilla and Feldman~\cite[Corollary~2.2]{BBF16}.

\begin{lemma}\label{lem:convex-basic}
The following are equivalent.
\begin{enumerate}[label=\textup{(\roman*)}]
\item $S$ has no non-trivial closed invariant convex set.
\item For every non-zero $x\in X$, the convex hull of $\cO_S(x)$ is
 dense in $X$.
\item For all non-zero $x\in X$ and $x^*\in X^*$,
 $\sup_{n\ge0}\re\ip{S^nx}{x^*}=+\infty$.
\end{enumerate}
\end{lemma}

\begin{proof}
(i)$\Rightarrow$(ii). The closure of $\conv\cO_S(x)$ is closed and
convex, and it is invariant, because
$S(\conv\cO_S(x))=\conv\cO_S(Sx)\subset\conv\cO_S(x)$ and $S$ is
continuous. It contains $x\ne0$, so it is $X$.

(ii)$\Rightarrow$(iii). If $\re\ip{S^nx}{x^*}\le c$ for all $n$, then
$\re x^*\le c$ on the closure of $\conv\cO_S(x)$, which is therefore
not $X$, as $x^*\ne0$.

(iii)$\Rightarrow$(i). Let $C$ be a closed invariant convex set other
than $\emptyset$, $\{0\}$ and $X$, and pick $x\in C\setminus\{0\}$. By
the Hahn--Banach separation theorem, applied to $C$ and a point of
$X\setminus C$, there are $x^*\ne0$ and $c\in\RR$ with $\re x^*\le c$
on $C$. Then $\re\ip{S^nx}{x^*}\le c$ for all $n$, contrary to (iii).
\end{proof}

\begin{lemma}\label{lem:necessary}
Let $X\ne\{0\}$, and let $S\in\Ctriv(X)$.
\begin{enumerate}[label=\textup{(\alph*)}]
\item $S\in\Ltriv(X)$. If $\dim X\ge2$, then $S$ has no eigenvectors,
 that is, no eigenvalues in $\FF$.
\item Every non-zero orbit of $S$ is unbounded; in particular
 $r(S)\ge1$.
\item If $X$ is reflexive, then the adjoint $S^*$ belongs to
 $\Ctriv(X^*)$. In particular, if $X$ is a Hilbert space, then the
 Hilbert space adjoint $S^*$ belongs to $\Ctriv(X)$.
\end{enumerate}
\end{lemma}

\begin{proof}
(a) Subspaces are convex. If $\dim X\ge2$, the line spanned by an
eigenvector is a non-trivial closed invariant subspace. (b) A bounded orbit has a bounded closed convex hull, which
is not $X$. If $r(S)<1$, then $S^n\to0$ in norm, and all orbits are
bounded. (c) Let $J\colon X\to X^{**}$ be the canonical embedding,
so that $\ip{x^*}{Jx}=\ip x{x^*}$. For $x\in X$ and $x^*\in X^*$,
\[
 \ip{S^{*n}x^*}{Jx}=\ip x{S^{*n}x^*}=\ip{S^nx}{x^*}\qquad(n\ge0).
\]
As $X$ is reflexive, every non-zero element of $X^{**}$ is $Jx$ for
some $x\ne0$. Hence condition (iii) of Lemma~\ref{lem:convex-basic}
for $S$ on $X$ gives the same condition for $S^*$ on $X^*$. For the
Hilbert space adjoint we have directly
$\re\ip{S^{*n}y}x=\re\overline{\ip x{S^{*n}y}}=\re\ip{S^nx}y$, and the
same argument applies.
\end{proof}

In (a) the restriction to eigenvalues in $\FF$ matters. On $X=\RR^2$
let $S(u_1,u_2)=(-2u_2,2u_1)$, that is, $2$ times the rotation by
$\pi/2$. For $x\ne0$ the vectors $x$ and $Sx$ are linearly independent,
and the orbit of $x$ contains $x$, $Sx$, $S^2x=-4x$ and $S^3x=-4Sx$; so
the closed convex hull $C$ of the orbit contains a disc about $0$. As
$S(C)\subset C$ and $S$ multiplies norms by $2$, we get $C=\RR^2$. So
$S\in\Ctriv(\RR^2)$, although $S_\CC$ has the eigenvalues $\pm2i$.

\begin{remark}[Restriction of scalars]\label{rem:realification}
Let $X$ be complex. Since convexity refers to real convex
combinations, a subset of $X$ is a closed convex set invariant under
$S$ if and only if it is a closed convex subset of $X_\rl$ invariant
under $S_\rl$. Hence $S\in\Ctriv(X)$ if and only if
$S_\rl\in\Ctriv(X_\rl)$, and then $S_\rl\in\Ltriv(X_\rl)$ by
Lemma~\ref{lem:necessary}(a). This is stronger than $S\in\Ltriv(X)$:
the invariant subspaces of $S_\rl$ are the closed real-linear
subspaces of $X$ invariant under $S$, and they need not be complex
subspaces. For instance, if $X=H_\RR\oplus iH_\RR$ is the
complexification of a real Hilbert space and $S$ maps $H_\RR$ into
itself, then $H_\RR$ is a non-trivial closed invariant convex set of
$S$.
\end{remark}

\section{Functionals which are bounded above on an orbit}\label{sec:pringsheim}

\subsection{The theorem}

The results away from the unit circle rest on the following theorem.
Recall that $\widetilde E=\{\overline z:z\in E\}$ and
$E^{-1}=\{1/z:z\in E\}$ for $E\subset\CC$ with $0\notin E$.

\begin{theorem}\label{thm:half-bounded}
Let $A$ be an operator on a Banach space $X$ over $\FF=\RR$ or $\CC$
with $0\notin\sigma(A)$. Assume that
\begin{enumerate}[label={(P$_\RR$)},leftmargin=3.2em]
\item if $\FF=\RR$, then $\sigma(A)\cap[0,\infty)=\emptyset$;
\end{enumerate}
\begin{enumerate}[label={(P$_\CC$)},leftmargin=3.2em]
\item if $\FF=\CC$, then $\sigma(A)^{-1}\subset K$ for a compact set
 $K\subset\CC$ such that $K\cap\widetilde K=\emptyset$ and
 $\CC\setminus(K\cup\widetilde K)$ is connected.
\end{enumerate}
Let $x\in X$, and let $\varphi$ be a continuous real-linear functional
on $X$.
\begin{enumerate}[label=\textup{(\alph*)}]
\item If $\varphi(A^nx)\le0$ for all $n\ge0$, then $\varphi(A^nx)=0$
 for all $n\ge0$.
\item Assume, in addition, that $\sigma(A)\cap\overline\DD=\emptyset$
 if $\FF=\RR$, and that $K\subset\DD$ if $\FF=\CC$. If
 $\sup_{n\ge0}\varphi(A^nx)<\infty$, then $\varphi(A^nx)=0$ for all
 $n\ge0$.
\end{enumerate}
In the complex case the conclusion is stronger: if $\varphi=\re x^*$
with $x^*\in X^*$, then $\ip{A^nx}{x^*}=0$ for all $n\ge0$.
\end{theorem}

The hypotheses of part (b) are those of Theorem~\ref{thm:A}; in the
complex case $K\subset\DD$ implies $\sigma(A)\cap\overline\DD=\emptyset$,
since $\sigma(A)^{-1}\subset K$. In the
complex case $K$ contains no real number, since a real number in $K$
would also lie in $\widetilde K$. The following lemma gives the
half-plane case (i) of Section~\ref{sec:intro}.

\begin{lemma}[Half-planes]\label{lem:half-plane}
Let $E\subset\CC$ be a compact set contained in the open lower
half-plane, and let $K$ be its closed convex hull. Then $K$ is a
compact subset of the open lower half-plane, $K\cap\widetilde
K=\emptyset$, and $\CC\setminus(K\cup\widetilde K)$ is connected. If
$E\subset\DD$, then $K\subset\DD$. In particular, if $\sigma(A)$ lies
in the open upper half-plane, then \textup{(P$_\CC$)} holds with $K$
the closed convex hull of $\sigma(A)^{-1}$, and $K\subset\DD$ if
$\sigma(A)\cap\overline\DD=\emptyset$; the same holds, with the roles
of the half-planes exchanged, if $\sigma(A)$ lies in the open lower
half-plane.
\end{lemma}

\begin{proof}
If $E=\emptyset$, then $K=\emptyset$, and there is nothing to prove; let
$E\ne\emptyset$. The closed convex hull of a compact set in $\CC$ is
compact, and it is contained in every closed convex set which contains
$E$. Since $E$ is
compact, it lies in a closed half-plane $\{\im z\le-\delta\}$ with
$\delta>0$, and so does $K$. Hence $K$ lies in the open lower
half-plane, $\widetilde K$ in the open upper half-plane, and
$K\cap\widetilde K=\emptyset$. If $E\subset\DD$, then $E$ lies in a
closed disc $\{|z|\le r\}$ with $r<1$, and so does $K$.

Let $\rho=\max\{|w|:w\in K\}$. We show that every point $z$ of
$G=\CC\setminus(K\cup\widetilde K)$ can be joined to the real axis by
a path in $G$; since the real axis is a connected subset of $G$, this
proves that $G$ is connected. If $\im z=0$ there is nothing to prove.
Let $\im z<0$, so that $z\notin K$. By the Hahn--Banach separation
theorem in $\CC=\RR^2$, there are a real-linear functional $\ell$ and a
number $c$ with $\ell(z)>c\ge\ell(w)$ for all $w\in K$. Choose
$\epsilon\in\{1,-1\}$ with $\epsilon\,\ell(1)\ge0$. Then
$\ell(z+\epsilon s)\ge\ell(z)>c$ for $s\ge0$, so the horizontal
half-line $\{z+\epsilon s:s\ge0\}$ does not meet $K$; it does not meet
$\widetilde K$ either, because it lies in the lower half-plane. Follow
it until $|\re(z+\epsilon s)|>\rho$, and then move vertically to the
real axis. The vertical segment stays in $\{|\re w|>\rho\}$, which
does not meet $K\cup\widetilde K$. If $\im z>0$, apply the same
argument to $\overline z$ and reflect the path.

For the last assertion note that $1/w=\overline w/|w|^2$, so that
$\sigma(A)^{-1}$ lies in the open lower half-plane if $\sigma(A)$ lies
in the open upper half-plane, and $\sigma(A)^{-1}\subset\DD$ if
$\sigma(A)\cap\overline\DD=\emptyset$.
\end{proof}

\subsection{Pringsheim's theorem, and the proof of Theorem~\ref{thm:half-bounded}}

The proof of Theorem~\ref{thm:half-bounded} uses a classical theorem
of Pringsheim~\cite[p.~235]{Remmert}, which we recall with its short
proof.

\begin{lemma}[Pringsheim]\label{lem:pringsheim}
Let $h(z)=\sum_{n\ge0}c_nz^n$ be a power series with $c_n\ge0$ and
radius of convergence $R\in(0,\infty)$. Then $h$ cannot be continued
holomorphically to a neighbourhood of $R$: for no $\varepsilon>0$ is
there a holomorphic function on $D(0,R)\cup D(R,\varepsilon)$ which
agrees with $h$ on $D(0,R)$. Here $D(a,r)=\{z\in\CC:|z-a|<r\}$ denotes
the open disc with centre $a$ and radius $r$.
\end{lemma}

\begin{proof}
Suppose that such a continuation $\widetilde h$ exists on
$W=D(0,R)\cup D(R,\varepsilon)$. The closed disc
$\overline D(R/2,R/2)$ meets the circle $|z|=R$ only at the point $R$,
so it is contained in $W$. By compactness, there is $s>0$ such that the
open disc $D(R/2,R/2+2s)$ is also contained in $W$. Hence the Taylor
series of $\widetilde h$ at the point $R/2$ converges on this disc, in
particular at $R+s$. The derivatives of $h$ at $R/2$ are
$h^{(k)}(R/2)=\sum_{n\ge k}n(n-1)\cdots(n-k+1)c_n(R/2)^{n-k}$. Hence
\[
 \sum_{k\ge0}\frac{h^{(k)}(R/2)}{k!}\Bigl(\frac R2+s\Bigr)^k
 =\sum_{k\ge0}\sum_{n\ge k}\binom nkc_n\Bigl(\frac R2\Bigr)^{n-k}
   \Bigl(\frac R2+s\Bigr)^k
 =\sum_{n\ge0}c_n(R+s)^n .
\]
The interchange of the summations is allowed because all terms are
non-negative. So $\sum_nc_n(R+s)^n<\infty$, which contradicts the
definition of $R$.
\end{proof}

We use the lemma in the following form.

\begin{lemma}\label{lem:pringsheim-use}
Let $0<R<\infty$, and let $g$ be holomorphic on an open set $G$ which
contains the segment $[0,R]$. Suppose that $g(z)=\sum_nb_nz^n$ near
$0$, where the $b_n$ are real numbers with $b_n\le M$ for all $n$, for
some $M\in\RR$. Suppose also that $R<1$ if $M\ne0$. Then the radius of
convergence of the series $\sum_nb_nz^n$ is not $R$.
\end{lemma}

\begin{proof}
Suppose that it is $R$. The series $h(z)=\sum_n(M-b_n)z^n$ has
non-negative coefficients. Its radius of convergence is also $R$,
because the series $\sum_nMz^n$ is zero or has radius $1>R$. Near $0$,
$h$ coincides with $M/(1-z)-g(z)$, where the term $M/(1-z)$ is
absent if $M=0$. For small $\varepsilon>0$ this
function is holomorphic on the stadium
$N=\{z:\operatorname{dist}(z,[0,R])<\varepsilon\}$, which is contained
in $G$ and, if $M\ne0$, does not contain the point $1$. The set
$D(0,R)\cap N$ is convex, hence connected, and it contains $0$. By the
identity theorem, $h=M/(1-z)-g$ on $D(0,R)\cap N$. Thus $h$ has a
holomorphic continuation to $D(0,R)\cup N$, which contradicts
Lemma~\ref{lem:pringsheim}.
\end{proof}

We also need an elementary topological fact.

\begin{lemma}\label{lem:topology}
Let $L\subset\DD$ be a compact set such that $\CC\setminus L$ is
connected. Then $\DD\setminus L$ is connected.
\end{lemma}

\begin{proof}
Choose $r<1$ with $L\subset\{|z|\le r\}$. The annulus
$\{r<|z|<1\}$ is connected and contained in $\DD\setminus L$. Let $U$
be a component of $\DD\setminus L$, and suppose that $U$ does not meet
the annulus. Then the closure of $U$ does not meet the unit circle, so
every boundary point of $U$ lies in $L$. Hence $U$ is open and closed
in $\CC\setminus L$, and so $U=\CC\setminus L$, which is absurd since
$U$ is bounded. Thus every component of $\DD\setminus L$ meets the
annulus, and there is only one.
\end{proof}

\begin{proof}[Proof of Theorem~\ref{thm:half-bounded}]
\emph{The complex case.} Write $\varphi=\re x^*$ with $x^*\in X^*$,
and put $b_n=\re\ip{A^nx}{x^*}$. In (a) we put $M=0$, and in (b) we
let $M$ be an upper bound for the numbers $b_n$; thus $b_n\le M$ in
both cases. The function
\[
 f(z)=\ip{(I-zA)^{-1}x}{x^*}
\]
is holomorphic on $\CC\setminus K$, because $I-zA$ is invertible when
$z=0$ or $1/z\notin\sigma(A)$. Near $0$ it has the expansion
$f(z)=\sum_{n\ge0}\ip{A^nx}{x^*}z^n$. Moreover $f(z)\to0$ as
$z\to\infty$: the operator $A$ is invertible, and
$(I-zA)^{-1}=-z^{-1}(A-z^{-1}I)^{-1}$. The reflected function
$f^\#(z)=\overline{f(\overline z)}$ is holomorphic on
$\CC\setminus\widetilde K$. Hence
\[
 g=\tfrac12(f+f^\#)\quad\text{is holomorphic on }
 G=\CC\setminus\bigl(K\cup\widetilde K\bigr),\qquad
 g(z)=\sum_{n\ge0}b_nz^n\ \text{ near }0 .
\]
Let $R>0$ be the radius of convergence of the series $\sum_nb_nz^n$,
and let $g_0$ be its sum on the disc $|z|<R$.

We claim that $R=\infty$ in case (a) and $R\ge1$ in case (b).
Otherwise $R$ is finite, and $R<1$ in case (b). Since $K\cup\widetilde
K$ contains no real number, the open set $G$ contains the segment
$[0,R]$, and Lemma~\ref{lem:pringsheim-use} gives a contradiction.

Put $\Omega=\CC$ in case (a) and $\Omega=\DD$ in case (b). By the
claim, $g_0$ is holomorphic on $\Omega$. The open set
$\Omega\setminus(K\cup\widetilde K)$ is connected: in case (a) by
hypothesis, and in case (b) by Lemma~\ref{lem:topology}, applied to
$L=K\cup\widetilde K\subset\DD$. It contains a neighbourhood of $0$.
By the identity theorem, $g_0=g$ on this set; that is,
\[
 f=2g_0-f^\#\qquad\text{on }\Omega\setminus\bigl(K\cup\widetilde K\bigr).
\]
The right-hand side is holomorphic on $\Omega\setminus\widetilde K$,
which contains $K$, because $K\cap\widetilde K=\emptyset$ and
$K\subset\Omega$. Hence $f$ extends to a holomorphic function on
$(\CC\setminus K)\cup(\Omega\setminus\widetilde K)=\CC$. This entire
function tends to $0$ at infinity, so it vanishes identically by
Liouville's theorem. Therefore all the Taylor coefficients
$\ip{A^nx}{x^*}$ of $f$ at $0$ vanish.

\emph{The real case.} Let $A_\CC$ and $\varphi_\CC$ be the
complexifications of $A$ and $\varphi$, and put $K=\sigma(A)^{-1}$.
This is a compact set, symmetric with respect to the real axis, and it
does not meet $[0,\infty)$. The function
$f(z)=\varphi_\CC((I-zA_\CC)^{-1}x)$ is holomorphic on
$\CC\setminus K$, it tends to $0$ at infinity, and its Taylor
coefficients at $0$ are the real numbers $b_n=\varphi(A^nx)$. Let $M$
be as above, let $R$ be the radius of convergence of
$\sum_nb_nz^n$, and let $g_0$ be its sum. Since $[0,\infty)\subset
\CC\setminus K$, Lemma~\ref{lem:pringsheim-use}, applied with $g=f$,
shows that $R=\infty$ in case (a) and $R\ge1$ in case (b).

Put $\Omega=\CC$ in case (a) and $\Omega=\DD$ in case (b); then
$g_0$ is holomorphic on $\Omega$. In case (b), $K\subset\DD$ because
$\sigma(A)\cap\overline\DD=\emptyset$. So in both cases there is $r>0$,
with $r<1$ in case (b), such that $K\subset\{|z|\le r\}$, and the
connected set $\Omega_r=\{z\in\Omega:|z|>r\}$ lies in
$\Omega\setminus K$. Let $W$ be the component of the open set
$\Omega\setminus K$ which contains $0$. It contains the connected set
$[0,\infty)\cap\Omega$, which meets $\Omega_r$; hence
$\Omega_r\subset W$. By the identity theorem, $g_0=f$ on $W$, and in
particular on $\Omega_r$. Hence $g_0$ on $\Omega$ and $f$ on
$\{|z|>r\}$ together define an entire function, which tends to $0$ at
infinity. It vanishes identically, and all $b_n$ vanish.
\end{proof}

\subsection{Convex hulls of orbits, and the proof of Theorem~\ref{thm:A}}

\begin{corollary}\label{cor:hull}
Let $A$ be as in Theorem~\ref{thm:half-bounded}, and let $x\in X$.
\begin{enumerate}[label=\textup{(\alph*)}]
\item The closed convex cone generated by the orbit of $x$ is the
 closed linear span of this orbit.
\item If the additional hypotheses of
 Theorem~\textup{\ref{thm:half-bounded}(b)} hold, then the closed convex
 hull of the orbit of $x$ is the closed linear span of this orbit.
\end{enumerate}
Here the linear span is taken over the scalar field of $X$.
\end{corollary}

\begin{proof}
Let $E$ be the closed linear span of the orbit over $\FF$, and let
$C\subset E$ be the closed convex cone, respectively the closed convex
hull, generated by the orbit. Suppose that some $y\in E$ does not
belong to $C$. By the Hahn--Banach separation theorem, applied in $X$
regarded as a real Banach space, there are a continuous real-linear
functional $\varphi$ and a real number $M$ such that $\varphi\le M$ on
$C$ and $\varphi(y)>M$. In (a) we may take $M=0$, since $C$ is a cone.
In (b) we have $M\ge\varphi(x)$. We claim that $\varphi$ vanishes on
$E$. In the real case, Theorem~\ref{thm:half-bounded} gives
$\varphi(A^nx)=0$ for all $n$, and $E$ is the closed real span of the
orbit. In the complex case this is not enough: a real-linear
functional which vanishes at $A^nx$ need not vanish at $iA^nx$, and $E$
is the closed \emph{complex} span. Here we use the stronger conclusion
of Theorem~\ref{thm:half-bounded}: writing $\varphi=\re x^*$, we have
$\ip{A^nx}{x^*}=0$ for all $n$, so that $x^*$, and hence $\varphi$,
vanishes on all complex linear combinations of the vectors $A^nx$, and
by continuity on $E$. This proves the claim. It gives $M\ge0$ and
$\varphi(y)=0$, a contradiction.
\end{proof}

\begin{proof}[Proof of Theorem~\ref{thm:A}]
The hypotheses of Theorem~\ref{thm:A} are those of
Theorem~\ref{thm:half-bounded}(b). Part (a) is therefore
Corollary~\ref{cor:hull}(b). For (b), let $C$ be a non-empty closed
convex invariant set. For $x\in C$ let $E_x$ be the closed linear span
of the orbit of $x$. By part (a), $E_x$ is the closed convex hull of
the orbit, so $E_x\subset C$. Thus $C$ is a union of linear subspaces.
So $C$ contains $0$ and is stable under multiplication by scalars;
being convex, it is then stable under addition, because
$x+y=2\cdot\frac12(x+y)$. Hence $C$ is a closed invariant subspace.
The converse is clear.
\end{proof}

\begin{remark}[The connectedness condition]\label{rem:annulus}
In the complex case of Theorem~\ref{thm:A} the condition that
$\CC\setminus(K\cup\widetilde K)$ be connected cannot be replaced by
the condition $\sigma(A)\cap\widetilde{\sigma(A)}=\emptyset$. Let
$\Gamma=\{4i+e^{is}:s\in\RR\}$, let $X=C(\Gamma)\oplus\CC$, and let
$A=M_z\oplus(-4i)$, where $M_z$ is the multiplication by the
coordinate $z$ on $C(\Gamma)$. Then $\sigma(A)=\Gamma\cup\{-4i\}$; it
does not meet $\overline\DD$, and it does not meet its reflection
$\widetilde\Gamma\cup\{4i\}$. Let $x=(1,1)$, and let $m$ be the
normalised arc length measure on $\Gamma$. By the mean value property,
every polynomial $p$ with real coefficients satisfies
\[
 \int_\Gamma p\,dm=p(4i)=\overline{p(-4i)} .
\]
So the continuous real-linear map $\psi(f,c)=\int_\Gamma f\,dm-\overline
c$ from $X$ to $\CC$ vanishes at every vector $p(A)x=(p|_\Gamma,p(-4i))$
with $p$ real, hence on the closed convex hull of the orbit of $x$. But
$\psi(ix)=2i\ne0$, although $ix$ lies in the closed linear span of the
orbit. In this example $\sigma(A)^{-1}$ contains the circle
$\Gamma^{-1}$, which surrounds the point $-i/4=\overline{1/(-4i)}$.
Let $K\supset\sigma(A)^{-1}$ be compact with $K\cap\widetilde
K=\emptyset$; then $-i/4\in\widetilde K$. The bounded component $U$ of
$\CC\setminus\Gamma^{-1}$ contains $-i/4$, and it is not contained in
$K\cup\widetilde K$: otherwise the connected set $U$, which meets
$\widetilde K$, would lie in $\widetilde K$, and then
$\Gamma^{-1}\subset\overline U\subset\widetilde K$, which is absurd. A
point of $U\setminus(K\cup\widetilde K)$ lies in a bounded component of
$\CC\setminus(K\cup\widetilde K)$, since $\Gamma^{-1}\subset K$. So
$\CC\setminus(K\cup\widetilde K)$ is not connected, and (A$_\CC$)
fails.
\end{remark}

\begin{corollary}[An operator-norm version]\label{cor:norm}
Let $A$ be as in Theorem~\textup{\ref{thm:half-bounded}}. Then, in the
operator norm of $\BB(X)$, the closed convex cone generated by
$\{A^n:n\ge0\}$ is the closure of $\FF[A]=\{p(A):p\in\FF[z]\}$. If, in
addition, $A$ satisfies the hypotheses of Theorem~\textup{\ref{thm:A}},
then the closed convex hull of $\{A^n:n\ge0\}$ is the closure of
$\FF[A]$.
\end{corollary}

\begin{proof}
Let $L_A$ be the left multiplication $B\mapsto AB$ on the Banach space
$\BB(X)$. If $X$ is complex and $\mu\notin\sigma(A)$, then
$L_A-\mu I=L_{A-\mu I}$ has the inverse $L_{(A-\mu I)^{-1}}$; so
$\sigma(L_A)\subset\sigma(A)$. If $X$ is real, the map $B+iC\mapsto
B_\CC+iC_\CC$ is a linear isomorphism of $\BB(X)_\CC$ onto
$\BB(X_\CC)$, because every complex-linear operator $W$ on $X_\CC$ is
$B_\CC+iC_\CC$, with $Bu=\re Wu$ and $Cu=\im Wu$ for $u\in X$. It
carries $(L_A)_\CC$ to $L_{A_\CC}$, and therefore again
$\sigma(L_A)\subset\sigma(A)$. Hence $L_A$ satisfies the hypotheses
that $A$ satisfies, with the same set $K$ in the complex case. The
orbit of the vector $I$ under $L_A$ is $\{A^n:n\ge0\}$, and its closed
linear span is the closure of $\FF[A]$. Corollary~\ref{cor:hull},
applied to $L_A$ and $I$, gives both assertions.
\end{proof}

Evaluation at a vector $x$ gives back the conclusion of
Corollary~\ref{cor:hull} for each orbit. For multiplication operators
Corollary~\ref{cor:norm} contains a convex Stone--Weierstrass
theorem. Let $K_0\subset(-\infty,-1)$ be compact, and let $A=M_t$ be the
multiplication by the coordinate on the real space $C(K_0)$. Then
$\sigma(A)=K_0$, the hypothesis (A$_\RR$) holds, $\norm{p(A)}=\max_{K_0}|p|$,
and the real polynomials are dense in $C(K_0)$. So the convex
polynomials, that is, the convex combinations of the monomials
$1,t,t^2,\dots$, are uniformly dense in $C(K_0)$. For intervals
$K_0=[a,b]$ this is the sufficiency part of the convex Stone--Weierstrass
theorem of Feldman and McGuire~\cite[Theorem~6.3]{FM15}, which states
that the convex polynomials are dense in $C([a,b])$ if and only if
$b<-1$. In the same way, if $K_0\subset\CC$ is compact, does not meet
$\overline\DD$ and lies in one of the open half-planes bounded by the
real axis, then the convex polynomials are uniformly dense in the
closure of the polynomials in $C(K_0)$. For multiplication operators
on $L^2_\RR(\mu)$, Feldman and McGuire~\cite[Theorem~8.1]{FM15} showed
that the closed invariant convex sets are the closed invariant
subspaces if and only if $\mu([-1,\infty))=0$; this includes measures
whose support contains $-1$, a case on the unit circle which is not
covered by Theorem~\ref{thm:A}.

\subsection{Translates of operators}

\begin{corollary}[Translates of quasinilpotent operators]\label{cor:translate}
Let $Q$ be a quasinilpotent operator on a complex Banach space $X$ with
$\Lat(Q)=\{\{0\},X\}$, and let $\lambda\in\CC\setminus\RR$ with
$|\lambda|>1$; for instance $\lambda=2i$. Then the operator
$S=\lambda I+Q$ has no non-trivial closed invariant convex set, and
every non-zero vector is convex-cyclic for $S$. Nevertheless
\[
 \norm{S^nx}\longrightarrow\infty\qquad\text{and}\qquad
 \norm{S^nx}^{1/n}\longrightarrow|\lambda|\qquad(x\ne0).
\]
If $X$ is real, the same statements hold for $S=\lambda I+Q$ with
$\lambda$ real and $\lambda<-1$.
\end{corollary}

\begin{proof}
Here $\sigma(S)=\{\lambda\}$, and Theorem~\ref{thm:A} applies, with
$K=\{1/\lambda\}$ in the complex case. The operators $S$ and $Q$ have
the same invariant subspaces, so the only closed invariant convex sets
of $S$ are $\emptyset$, $\{0\}$ and $X$. Moreover
$r(S^{-1})=1/|\lambda|<1$, and
\[
 \frac{\norm x}{\norm{S^{-n}}}\le\norm{S^nx}\le\norm{S^n}\norm x .
\]
Both bounds have $n$th roots which tend to $|\lambda|$.
\end{proof}

For an arbitrary quasinilpotent operator $Q$ and $S=\lambda I+Q$ as
above, Theorem~\ref{thm:A} says that the non-empty closed invariant
convex sets of $S$ are exactly the closed invariant subspaces of $Q$.
The next statement extends this to every operator.

\begin{corollary}[A reformulation of the invariant subspace problem]
\label{cor:affine}
Let $B$ be an operator on a complex Banach space, let $c>r(B)+1$, and
put $S=B+icI$. The non-empty closed invariant convex sets of $S$ are
exactly the closed invariant subspaces of $B$. On a real Banach space
the same holds for $S=B-cI$.
\end{corollary}

\begin{proof}
By the spectral mapping theorem, $\sigma(S)$ is contained in the
closed disc with centre $ic$, respectively $-c$, and radius $r(B)$.
Every $w$ in this disc satisfies $|w|\ge c-r(B)>1$. In the complex
case $\im w\ge c-r(B)>0$, so Lemma~\ref{lem:half-plane} gives
(A$_\CC$); in the real case $\re w\le r(B)-c<0$, so (A$_\RR$) holds.
Thus Theorem~\ref{thm:A} applies to $S$, and $S$ and $B$ have the same
invariant subspaces.
\end{proof}

More generally, the same conclusion holds whenever $\sigma(B)+ic$ lies
in the open upper half-plane and outside $\overline\DD$, respectively
whenever $\sigma(B)-c$ does not meet $\overline\DD\cup[0,\infty)$.
Thus the invariant subspace problem for an operator $B$ on a complex
Banach space is equivalent to the problem whether the translate
$B+icI$ has a closed invariant convex set other than $\emptyset$,
$\{0\}$ and the whole space.

\subsection{Closed invariant sets which are stable under addition}

The cone version, Corollary~\ref{cor:hull}(a), needs no condition on
the size of the spectrum. It gives the following result, in which no
condition on $|\lambda|$ is imposed.

\begin{theorem}[Closed additive invariant sets]\label{thm:additive}
Let $Q$ be a quasinilpotent operator on a complex Banach space $X$ with
$\dim X\ge2$ and $\Lat(Q)=\{\{0\},X\}$, let $\lambda\in\CC\setminus\RR$,
and put $S=\lambda I+Q$. If $F$ is a closed set with $S(F)\subset F$
and $F+F\subset F$, then $F$ is $\emptyset$, $\{0\}$ or $X$.
\end{theorem}

\begin{proof}
\emph{Step 1: a polynomial with non-negative integer coefficients.} The
polynomial $P$ constructed below has real coefficients, so that
$P(\overline\lambda)=\overline{P(\lambda)}$; replacing $\lambda$ by
$\overline\lambda$ if necessary, we may assume that
$0<\theta=\arg\lambda<\pi$. Let $k=\lfloor\pi/\theta\rfloor\ge1$. Then
$k\theta\le\pi<(k+1)\theta$, and the rays through $\lambda^k$ and
$\lambda^{k+1}$ enclose an angle $\theta<\pi$ which contains the
negative real axis. Hence there are real numbers $a,b\ge0$ with
\[
 -1=a\lambda^k+b\lambda^{k+1}.
\]
Let $N\ge1$ be an integer. Divide $[0,1)^2$ into $N^2$ half-open squares
of side $1/N$. Two of the $N^2+1$ points
$(ja-\lfloor ja\rfloor,\,jb-\lfloor jb\rfloor)$, $0\le j\le N^2$, lie in
the same square. Subtracting the one with the smaller index from the
other, we obtain integers $q\ge1$ and $m,n$ with $|qa-m|<1/N$ and
$|qb-n|<1/N$; as $qa,qb\ge0$, we have $m,n\ge0$. Put
$P(z)=q+mz^k+nz^{k+1}$. Then
\[
 P(\lambda)=q\bigl(1+a\lambda^k+b\lambda^{k+1}\bigr)
 +(m-qa)\lambda^k+(n-qb)\lambda^{k+1},\qquad
 |P(\lambda)|<\frac{|\lambda|^k+|\lambda|^{k+1}}N<1
\]
if $N$ is large enough, which we assume. Thus $P$ has non-negative
integer coefficients, its constant term is $q\ge1$, and $P$ is not
constant, since otherwise $|P(\lambda)|=q\ge1$.

\emph{Step 2: $F$ is a group.} Put $L=P(S)$. If $u\in F$, then
$Lu=qu+mS^ku+nS^{k+1}u$ is a sum of $q+m+n\ge1$ vectors of $F$, so
$L(F)\subset F$. By the spectral mapping theorem,
$\sigma(L)=\{P(\lambda)\}$, and $r(L)<1$. The operator $Q$ is injective,
because $\ker Q$ is an invariant subspace and $Q\ne0$, as $\Lat(0)$ is
not trivial when $\dim X\ge2$. Write $P(\lambda+z)=z^sh(z)$ with a
polynomial $h$ such that $h(0)\ne0$; then $L=Q^sh(Q)$, where $h(Q)$ is
invertible because $\sigma(h(Q))=\{h(0)\}$. So $L$ is injective. Now let
$u\in F$ and $j\ge1$. The polynomial $P^j-1$ is non-zero and has
non-negative integer coefficients, since $P^j$ is not constant and has
constant term $q^j\ge1$. Hence $L^ju-u=(P^j-1)(S)u$ is a non-empty
finite sum of vectors $S^ru\in F$, and so belongs to $F$. As $j\to\infty$,
$L^ju\to0$, because $r(L)<1$. Since $F$ is closed, $-u\in F$. So, if
$F\ne\emptyset$, then $F$ is a closed additive subgroup of $X$, and
$0\in F$.

\emph{Step 3: density.} Suppose that $F$ contains a vector $x\ne0$. Let
$d\ge1$ be the degree of $P$, write $P(z)=\sum_{r=0}^dp_rz^r$ with
$p_d\ge1$, and for $N\ge0$ let $V_N$ be the closed real-linear span of
the vectors $S^rL^jx$ with $0\le r<d$ and $j\ge N$. This space is
invariant under $S$: for $r+1<d$ this is clear, and
\[
 S^dL^jx=\frac1{p_d}\Bigl(L^{j+1}x-\sum_{r<d}p_rS^rL^jx\Bigr)\in V_N .
\]
It contains $L^Nx$, which is non-zero because $L$ is injective. Hence
$V_N$ contains the closed convex cone generated by the orbit of $L^Nx$
under $S$. By Corollary~\ref{cor:hull}(a), applied to $S$, with
$K=\{1/\lambda\}$, this cone is the closed complex linear span of the
orbit. That span is a non-zero closed invariant subspace of $S$, hence
of $Q$, and so it is $X$. Thus $V_N=X$ for every $N$.

Choose $q'$ with $r(L)<q'<1$. By the spectral radius formula,
$\norm{L^j}\le q'^{\,j}$ for all large $j$, so the numbers
$\epsilon_N=\sum_{j\ge N}\sum_{r<d}\norm{S^rL^jx}$ are finite and tend to
$0$ as $N\to\infty$. Let $v\in X$ and $\eta>0$. Choose $N$ with
$\epsilon_N<\eta$, and then, as $V_N=X$, a finite combination
$\sum c_{r,j}S^rL^jx$ with real coefficients and $j\ge N$ such that
$\norm{v-\sum c_{r,j}S^rL^jx}<\eta$. Let $m_{r,j}$ be an integer with
$|c_{r,j}-m_{r,j}|\le\frac12$. Then $u=\sum m_{r,j}S^rL^jx$ satisfies
$\norm{v-u}<\eta+\epsilon_N<2\eta$, and $u\in F$, because $F$ is an
additive group which is invariant under $S$ and $L$. Hence $F$ is dense
in $X$, and $F=X$.
\end{proof}

For $\lambda=2i$ one may take $P(z)=z^2+4$, for which $P(2i)=0$. The
hypothesis $\dim X\ge2$ cannot be omitted: on $X=\CC$, where $Q=0$, the
lattice $\ZZ+2i\ZZ$ is a non-trivial closed set which is stable under
addition and invariant under multiplication by $2i$. For closed
invariant convex sets, on the other hand, the condition $|\lambda|\ge1$
is necessary (Lemma~\ref{lem:necessary}(b)).

\begin{remark}[Connected invariant sets]
Connectedness alone is a weaker requirement. Let $Q$ be as in
Theorem~\ref{thm:additive}, let $S=2iI+Q$ and $x\ne0$, and let $L$ be
the segment with end points $x$ and $Sx$. It does not contain $0$:
otherwise $(1-s)x+sSx=0$ for some $s\in(0,1]$, and $s\ne1$ because $S$
is invertible, so that $-(1-s)/s<0$ would be an eigenvalue of $S$,
whereas $\sigma(S)=\{2i\}$. The segments $S^nL$, $n\ge0$, are joined
end to end, and
$\min_{v\in L}\norm{S^nv}\ge\min_{v\in L}\norm v/\norm{S^{-n}}\to\infty$.
So their union is a locally finite union of compact sets. It is a
closed, connected, invariant set which does not contain $0$, although
$S$ has no non-trivial closed invariant convex set.
\end{remark}

\section{Poisson averages and Markov's inequality}\label{sec:poisson}

In this section $X$ is a Banach space over $\FF=\RR$ or $\CC$.

\subsection{Poisson averages of orbits}

For $t\ge0$ and $n\ge0$ let $\pi_n(t)=e^{-t}t^n/n!$ be the Poisson
weights; they are non-negative and $\sum_n\pi_n(t)=1$. Let $Q$ be a
quasinilpotent operator on $X$. For every $\varepsilon>0$ there is
$C_\varepsilon$ with $\norm{Q^k}\le C_\varepsilon\varepsilon^k$ for all
$k\ge0$, and therefore
\begin{equation}\label{eq:growth}
 \norm{(I+Q)^n}\le\sum_k\binom nk C_\varepsilon\varepsilon^k
 =C_\varepsilon(1+\varepsilon)^n,
 \qquad
 \norm{e^{zQ}}\le C_\varepsilon e^{\varepsilon|z|}\quad(z\in\FF).
\end{equation}
For $x\in X$ and $x^*\in X^*$ put
\[
 b_n=\ip{(I+Q)^nx}{x^*},\qquad F(z)=\ip{e^{zQ}x}{x^*}.
\]
By~\eqref{eq:growth} the series below converge absolutely, and for
every scalar $w$
\begin{equation}\label{eq:poisson}
 \sum_{n\ge0}\pi_n(t)\,w^n(I+Q)^n=e^{-t}e^{tw(I+Q)}=e^{t(w-1)}e^{twQ},
 \qquad
 \sum_{n\ge0}\pi_n(t)\,w^nb_n=e^{t(w-1)}F(tw).
\end{equation}

\begin{lemma}[Poisson averaging]\label{lem:poisson}
Let $Q$ be a quasinilpotent operator on $X$, and let $x\in X$,
$x^*\in X^*$.
\begin{enumerate}[label=\textup{(\alph*)}]
\item Let $X$ be complex. If $\theta\in\RR\setminus\pi\ZZ$ and
 $\sup_n\re(e^{in\theta}b_n)<\infty$, then
 $\sup_{t\ge0}|F(t)|<\infty$.
\item Let $X$ be real. If $\sup_n(-1)^nb_n<\infty$, then
 $\sup_{t\ge0}|F(t)|<\infty$.
\end{enumerate}
\end{lemma}

\begin{proof}
(a) Choose $C\ge0$ with $\re(e^{in\theta}b_n)\le C$ for all $n$, and
put $u_n=C-\re(e^{in\theta}b_n)\ge0$. Then
$e^{-in\theta}u_n=Ce^{-in\theta}-\frac12b_n-\frac12e^{-2in\theta}\overline{b_n}$.
Since the weights are real, \eqref{eq:poisson} gives
\begin{align*}
 \sum_n\pi_n(t)e^{-in\theta}u_n
 &=Ce^{t(e^{-i\theta}-1)}-\tfrac12F(t)
 -\tfrac12\,\overline{e^{t(e^{2i\theta}-1)}F(te^{2i\theta})},\\
 \sum_n\pi_n(t)u_n&=C-\re\bigl(e^{t(e^{i\theta}-1)}F(te^{i\theta})\bigr).
\end{align*}
As $u_n\ge0$, the modulus of the first sum is at most the second sum.
Using $|e^{t(e^{i\vartheta}-1)}|=e^{-t(1-\cos\vartheta)}$ for real
$\vartheta$ we obtain
\[
 |F(t)|\le4C+2e^{-t(1-\cos\theta)}|F(te^{i\theta})|
 +e^{-t(1-\cos2\theta)}|F(te^{2i\theta})| .
\]
Because $\theta\notin\pi\ZZ$, the numbers $1-\cos\theta$ and
$1-\cos2\theta$ are positive. By~\eqref{eq:growth},
$|F(z)|\le C_\varepsilon\norm x\norm{x^*}e^{\varepsilon|z|}$ for every
$\varepsilon>0$. So the last two terms tend to $0$ as $t\to\infty$,
and $F$ is bounded on $[0,\infty)$.

(b) Choose $C\ge0$ with $(-1)^nb_n\le C$ for all $n$, and put
$u_n=C-(-1)^nb_n\ge0$. Then $(-1)^nu_n=(-1)^nC-b_n$, and
\eqref{eq:poisson}, with $w=1$ and $w=-1$, gives
\[
 \sum_n\pi_n(t)(-1)^nu_n=Ce^{-2t}-F(t),\qquad
 \sum_n\pi_n(t)u_n=C-e^{-2t}F(-t).
\]
As $u_n\ge0$, the modulus of the first sum is at most the second sum,
and hence $|F(t)|\le2C+e^{-2t}|F(-t)|$, which is bounded on
$[0,\infty)$ by~\eqref{eq:growth}.
\end{proof}

\begin{remark}[The excluded angles]\label{rem:angles}
The proof of (a) needs $1-\cos\theta>0$, that is,
$\theta\notin2\pi\ZZ$, and $1-\cos2\theta>0$, that is,
$\theta\notin\pi\ZZ$. The second condition comes from the term with
$\overline{b_n}$, which appears because only the real part of
$e^{in\theta}b_n$ is controlled. For $\theta=0$ the factor
$e^{-t(1-\cos\theta)}$ does not decay. For $\theta=\pi$ the factor
$e^{-t(1-\cos2\theta)}$ equals $1$ and $F(te^{2i\theta})=F(t)$, so that
the inequality becomes vacuous. In the real case (b) the numbers $b_n$
are real, no conjugate term appears, and $\theta=\pi$ is allowed. This
is why negative real scalars can be treated on real spaces
(Corollary~\ref{cor:B2}), but not by part (a) on complex spaces
(compare Proposition~\ref{prop:negative}), and why positive real
scalars are not covered at all (Section~\ref{sec:real-scalars}).
\end{remark}

\begin{remark}[Comparison with Theorem~\ref{thm:half-bounded}]\label{rem:pringsheim}
Let $S=\lambda(I+Q)$ with $\lambda\ne0$. The generating function
$f(z)=\sum_n\ip{S^nx}{x^*}z^n=\ip{(I-zS)^{-1}x}{x^*}$ is holomorphic on
$\CC\setminus\{1/\lambda\}$ and tends to $0$ at infinity. So $1/\lambda$
is its only possible singularity, and, by Liouville's theorem, it is a
genuine singularity unless $f$ vanishes identically. Suppose that
$|\lambda|>1$, with $\lambda\notin\RR$ if $X$ is complex and
$\lambda<-1$ if $X$ is real, and that the real parts of the
coefficients $\ip{S^nx}{x^*}$ are bounded above by $C$. Then
Theorem~\ref{thm:half-bounded}(b) forces all the coefficients to
vanish. In the complex case, Pringsheim's theorem, applied to the
series with non-negative coefficients $C-\re\ip{S^nx}{x^*}$, first
shows that the Taylor series of the symmetrised function
$\frac12(f+f^\#)$ converges on the unit disc; reflection then continues
$f$ across $1/\lambda$, and Liouville's theorem gives $f=0$. The
restriction on $\lambda$ is needed. On $X=\CC$, with $Q=0$ and $x=1$,
the functional $x^*(z)=-z$ gives the coefficients $-2^n$ for $\lambda=2$,
which are bounded above and do not vanish; and $x^*(z)=iz$ gives the
coefficients $i(-2)^n$ for $\lambda=-2$, whose real parts vanish. If
$|\lambda|=1$, the point $1/\lambda$ lies on the circle of convergence,
and nothing of this survives. Lemma~\ref{lem:poisson} uses instead the
nature of the singularity: the averages $e^{t(w-1)}F(tw)$ decay along
$|w|=1$, $w\ne1$, because $F$ has exponential type zero. The price is
that the conclusion is only boundedness of $F$ on a half-line. The
twist by $e^{-in\theta}$ is what isolates $F(t)$. Without it
($\theta=0$) one only obtains the one-sided bound $\re F(t)\le C$,
which carries no information on the size of the Taylor coefficients of
$F$; see Section~\ref{sec:real-scalars}.
\end{remark}

\subsection{Super-fast nilpotent approximation}

\begin{definition}\label{def:SA}
An operator $T$ on $X$ is \emph{super-fast approximable by
nilpotents}, $T\in\SA(X)$, if there are operators $N_j$, integers
$d_j\ge1$ with $N_j^{d_j}=0$, a constant
$M\ge\sup_j\max\{\norm T,\norm{N_j}\}$ and numbers $\ell_j>0$ such that
\begin{equation}\label{eq:SA}
 \ell_je^{M\ell_j}\norm{T-N_j}\le1\quad(j\ge1),
 \qquad\frac{\ell_j}{d_j^{\,2}}\longrightarrow\infty .
\end{equation}
\end{definition}

\begin{lemma}\label{lem:SA-qn}
Let $T\in\SA(X)$, with $N_j,d_j,M,\ell_j$ as in
Definition~\textup{\ref{def:SA}}.
\begin{enumerate}[label=\textup{(\alph*)}]
\item $\ell_j\to\infty$ and $\norm{T-N_j}\le1/\ell_j\to0$.
\item $T$ is quasinilpotent.
\item If $V\colon X\to Y$ is an invertible operator onto a Banach space
 $Y$, and $c$ is a non-zero scalar, then $cVTV^{-1}\in\SA(Y)$.
\end{enumerate}
\end{lemma}

\begin{proof}
(a) Since $d_j\ge1$, we have $\ell_j\ge\ell_j/d_j^{\,2}\to\infty$, and
\eqref{eq:SA} gives $\norm{T-N_j}\le1/\ell_j$.

(b) If $M=0$, then $T=0$. Let $M>0$. For every $j$,
\[
 T^{d_j}=T^{d_j}-N_j^{d_j}=\sum_{k=0}^{d_j-1}T^k(T-N_j)N_j^{d_j-1-k},
\]
and therefore, by \eqref{eq:SA},
\[
 \norm{T^{d_j}}\le d_jM^{d_j-1}\norm{T-N_j}
 \le\frac{d_jM^{d_j-1}e^{-M\ell_j}}{\ell_j}.
\]
For the indices $j$ with $\ell_j\ge1$ we take $d_j$th roots, and use
$d^{1/d}\le2$ for all integers $d\ge1$ and $M^{(d-1)/d}\le\max\{1,M\}$:
\[
 \norm{T^{d_j}}^{1/d_j}\le2\max\{1,M\}\exp\Bigl(-M\,\frac{\ell_j}{d_j}\Bigr).
\]
Since $\ell_j/d_j\ge\ell_j/d_j^{\,2}\to\infty$, the right-hand side
tends to $0$ as $j\to\infty$. As
$r(T)=\inf_{k\ge1}\norm{T^k}^{1/k}\le\norm{T^{d_j}}^{1/d_j}$ for every
$j$, we obtain $r(T)=0$. No monotonicity of the integers $d_j$ is
needed.

(c) Let $\kappa=\norm V\norm{V^{-1}}\ge1$. The operators
$cVN_jV^{-1}$ are nilpotent, with $(cVN_jV^{-1})^{d_j}=0$, and the
constant $|c|\kappa M$ and the numbers $\ell_j/(|c|\kappa)$
satisfy~\eqref{eq:SA} for $cVTV^{-1}$, because
$\norm{cVTV^{-1}-cVN_jV^{-1}}\le|c|\kappa\norm{T-N_j}$.
\end{proof}

\begin{lemma}\label{lem:star}
Let $T\in\BB(X)$.
\begin{enumerate}[label=\textup{(\alph*)}]
\item If $T$ satisfies \eqref{eq:star}, then $T$ is quasinilpotent.
\item If $T\in\SA(X)$, then $T$ satisfies \eqref{eq:star}.
\item The weighted shift $We_k=k^{-3}e_{k+1}$ $(k\ge1)$ on $\ell^2$
 satisfies \eqref{eq:star}, but it does not belong to $\SA(\ell^2)$.
\end{enumerate}
\end{lemma}

\begin{proof}
(a) Along a sequence $d\to\infty$ we have
$\norm{T^d}^{1/d}\le d^{-2}$, and $r(T)=\inf_k\norm{T^k}^{1/k}$.

(b) A nilpotent operator satisfies \eqref{eq:star} trivially. Let
$N_j,d_j,M,\ell_j$ be as in Definition~\ref{def:SA}. If $M=0$,
then $T=0$. Let $M>0$. If some integer $d$ equals $d_j$ for infinitely
many $j$, then
$\norm{T^d}\le dM^{d-1}\norm{T-N_j}\to0$ along these $j$, as in the
proof of Lemma~\ref{lem:SA-qn}(b), and $T^d=0$. Otherwise
$d_j\to\infty$, and the estimate in the proof of
Lemma~\ref{lem:SA-qn}(b) gives, for large $j$,
\[
 d_j^{\,2}\norm{T^{d_j}}^{1/d_j}
 \le2\max\{1,M\}\,d_j^{\,2}\exp\Bigl(-M\,\frac{\ell_j}{d_j^{\,2}}\,d_j\Bigr)
 \le2\max\{1,M\}\,d_j^{\,2}e^{-Md_j}\longrightarrow0,
\]
because $\ell_j/d_j^{\,2}\ge1$ for large $j$.

(c) We have $\norm{W^d}=\sup_k\prod_{i=k}^{k+d-1}i^{-3}=(d!)^{-3}$, and
$(d/e)^d\le d!\le d^d$. Hence
$d^{\,2}\norm{W^d}^{1/d}\le d^{\,2}(e/d)^3\to0$, and
$\norm{W^d}^{1/d}\ge d^{-3}$ for all $d$. If $W$ belonged to
$\SA(\ell^2)$, then, as $W$ is not nilpotent, the proof of (b) would
give $d_j\to\infty$ and $\norm{W^{d_j}}^{1/d_j}\le2\max\{1,M\}e^{-Md_j}$
for large $j$, with $M>0$, which contradicts
$\norm{W^{d_j}}^{1/d_j}\ge d_j^{-3}$.
\end{proof}

The operator $W$ in (c) has non-trivial invariant subspaces; it only
shows that \eqref{eq:star} is a weaker condition than super-fast
approximation.

\begin{lemma}[Markov's inequality]\label{lem:markov}
Let $p$ be a polynomial of degree at most $m$ with complex
coefficients, and let $L>0$. Then for $k\ge0$
\[
 |p^{(k)}(0)|\le\Bigl(\frac{2m^2}L\Bigr)^k\max_{0\le t\le L}|p(t)| .
\]
\end{lemma}

\begin{proof}
For a polynomial $q$ of degree at most $m$ with real coefficients,
A.~A.~Markov's inequality
$\max_{[-1,1]}|q'|\le m^2\max_{[-1,1]}|q|$
(see~\cite[Theorem~5.1.8]{BE95}), transported to $[0,L]$ by an affine
change of variable, gives $\max_{[0,L]}|q'|\le(2m^2/L)\max_{[0,L]}|q|$.
The same inequality holds for $p$. Indeed, let $t_0\in[0,L]$, and
choose $\alpha\in\CC$ with $|\alpha|=1$ and $\alpha
p'(t_0)=|p'(t_0)|$. The function $q(t)=\re(\alpha p(t))$, $t\in\RR$,
is a polynomial of degree at most $m$ with real coefficients, and
$q'(t_0)=|p'(t_0)|$ and $|q|\le|p|$. Iterating the inequality $k$
times, using that $p^{(j)}$ has degree at most $m$, gives the
assertion.
\end{proof}

\begin{proposition}\label{prop:markov}
Let $T\in\SA(X)$, let $x\in X$ and $x^*\in X^*$, and let
$\omega\in\FF$ with $|\omega|=1$. If
$\sup_{t\ge0}|\ip{e^{t\omega T}x}{x^*}|<\infty$, then
$\ip{T^kx}{x^*}=0$ for every $k\ge1$.
\end{proposition}

\begin{proof}
Let $N_j,d_j,M,\ell_j$ be as in Definition~\ref{def:SA}, and put
$F(t)=\ip{e^{t\omega T}x}{x^*}$ and
\[
 p_j(t)=\ip{e^{t\omega N_j}x}{x^*}
 =\sum_{k<d_j}\frac{t^k\omega^k}{k!}\ip{N_j^kx}{x^*} ;
\]
$p_j$ is a polynomial of degree less than $d_j$. For operators $A,B$
of norm at most $M$, Duhamel's formula
$e^{zA}-e^{zB}=\int_0^1e^{szA}\,z(A-B)\,e^{(1-s)zB}\,ds$ gives
$\norm{e^{zA}-e^{zB}}\le|z|e^{M|z|}\norm{A-B}$. Hence,
by~\eqref{eq:SA},
\[
 |F(t)-p_j(t)|\le te^{Mt}\norm{T-N_j}\norm x\norm{x^*}
 \le\norm x\norm{x^*}\qquad(0\le t\le\ell_j).
\]
If $|F|\le C$ on $[0,\infty)$, then $|p_j|\le C'=C+\norm x\norm{x^*}$
on $[0,\ell_j]$, and Lemma~\ref{lem:markov} gives, for $k\ge1$,
\[
 \bigl|\ip{N_j^kx}{x^*}\bigr|=|p_j^{(k)}(0)|
 \le C'\Bigl(\frac{2d_j^{\,2}}{\ell_j}\Bigr)^k\longrightarrow0
 \qquad(j\to\infty).
\]
Since $N_j\to T$ in norm and $\norm{N_j}\le M$, the left-hand side
tends to $|\ip{T^kx}{x^*}|$. So $\ip{T^kx}{x^*}=0$.
\end{proof}

\begin{proposition}\label{prop:markov-star}
Let $T\in\BB(X)$ satisfy \eqref{eq:star}, let $x\in X$ and
$x^*\in X^*$, and let $\omega\in\FF$ with $|\omega|=1$. If
$\sup_{t\ge0}|\ip{e^{t\omega T}x}{x^*}|<\infty$, then
$\ip{T^kx}{x^*}=0$ for every $k\ge1$.
\end{proposition}

\begin{proof}
Let $F(t)=\ip{e^{t\omega T}x}{x^*}$ and $C_0=\sup_{t\ge0}|F(t)|$. If $T$
is nilpotent, then $F$ is a polynomial which is bounded on $[0,\infty)$;
so it is constant, and its derivatives at $0$, which are the numbers
$\omega^k\ip{T^kx}{x^*}$, vanish for $k\ge1$. Let $T$ be not nilpotent,
and put $C=\max\{1,\norm T\}$ and $a_d=\norm{T^d}^{1/(2d)}>0$. By
\eqref{eq:star} there is a sequence of integers $d\to\infty$ along which
$d^{\,2}a_d^{\,2}\to0$, hence $da_d\to0$; we may assume that $a_d\le1$
along it. For such $d$ and $k\ge d$, write $k=md+r$ with $m\ge1$ and
$0\le r<d$. Then $2md\ge md+r=k$, and
\[
 \norm{T^k}\le\norm{T^d}^m\norm T^r=a_d^{\,2md}\norm T^r\le(Ca_d)^k .
\]
Put $L_d=d/(2eCa_d)$. For $0\le t\le L_d$, using $k!\ge(k/e)^k$,
\[
 \Bigl\lVert e^{t\omega T}-\sum_{k<d}\frac{(t\omega T)^k}{k!}\Bigr\rVert
 \le\sum_{k\ge d}\frac{(L_dCa_d)^k}{k!}
 \le\sum_{k\ge d}\Bigl(\frac{eL_dCa_d}k\Bigr)^k
 =\sum_{k\ge d}\Bigl(\frac d{2k}\Bigr)^k\le2^{1-d}\le1 .
\]
So the polynomial
$p_d(t)=\sum_{k<d}\frac{t^k\omega^k}{k!}\ip{T^kx}{x^*}$, of degree less
than $d$, satisfies $|p_d|\le C_0+\norm x\norm{x^*}$ on $[0,L_d]$.
Let $k\ge1$. For $d>k$, Lemma~\ref{lem:markov} gives
\[
 \bigl|\ip{T^kx}{x^*}\bigr|=|p_d^{(k)}(0)|
 \le\bigl(C_0+\norm x\norm{x^*}\bigr)\Bigl(\frac{2d^{\,2}}{L_d}\Bigr)^k
 =\bigl(C_0+\norm x\norm{x^*}\bigr)\bigl(4eC\,da_d\bigr)^k ,
\]
and the right-hand side tends to $0$ along the sequence. Hence
$\ip{T^kx}{x^*}=0$.
\end{proof}

\subsection{Proofs of Theorem~\ref{thm:B} and Corollaries~\ref{cor:B1} and~\ref{cor:B2}}

\begin{proof}[Proof of Theorem~\textup{\ref{thm:B}}]
The operator $T$ is quasinilpotent by Lemma~\ref{lem:SA-qn}(b),
respectively by Lemma~\ref{lem:star}(a), and $F_{x,x^*}$ is an entire
function which coincides with $z\mapsto\ip{e^{zT}x}{x^*}$ on $\FF$. Let
$x\ne0$ and $x^*\ne0$, and suppose that $F_{x,x^*}$ is bounded on a
half-line $\{z_0+t\omega:t\ge0\}$. Put $x'=e^{z_0T}x$; it is non-zero
because $e^{z_0T}$ is invertible. As
$F_{x,x^*}(z_0+t\omega)=\ip{e^{t\omega T}x'}{x^*}$,
Proposition~\ref{prop:markov}, respectively
Proposition~\ref{prop:markov-star}, gives $\ip{T^kx'}{x^*}=0$ for
$k\ge1$.
The closed linear span $Z$ of $\{T^kx':k\ge1\}$ is invariant under $T$
and contained in $\ker x^*\ne X$, so $Z=\{0\}$ and $Tx'=0$. Then
$\ker T$ is a non-zero invariant subspace, hence $\ker T=X$ and $T=0$.
This is impossible, because $\Lat(0)$ is not trivial when $\dim
X\ge2$.
\end{proof}

\begin{proof}[Proof of Corollary~\textup{\ref{cor:B1}}]
Write $\lambda=\rho e^{i\theta}$ with $\rho\ge1$ and
$\theta\in\RR\setminus\pi\ZZ$, and put $S=\lambda(I+wT)$ and $Q=wT$,
which is quasinilpotent. Suppose that $S$ has a non-trivial closed
invariant convex set. By Lemma~\ref{lem:convex-basic} there are
non-zero $x$, $x^*$ and $C\ge0$ with $\re\ip{S^nx}{x^*}\le C$ for all
$n$. With $b_n=\ip{(I+Q)^nx}{x^*}$ this reads
$\re(e^{in\theta}b_n)\le C\rho^{-n}\le C$. By
Lemma~\ref{lem:poisson}(a), the function
$t\mapsto\ip{e^{twT}x}{x^*}=F_{x,x^*}(tw)$ is bounded on $[0,\infty)$;
that is, $F_{x,x^*}$ is bounded on the half-line
$\{t\,w/|w|:t\ge0\}$. This contradicts Theorem~\ref{thm:B}. The
equivalent formulation is Lemma~\ref{lem:convex-basic}(iii), and the
assertion about $S^*$ follows from Lemma~\ref{lem:necessary}(c).
\end{proof}

\begin{proof}[Proof of Corollary~\textup{\ref{cor:B2}}]
Put $S=-\rho(I+wT)$ and $b_n=\ip{(I+wT)^nx}{x^*}$, which is real. As
above, a non-trivial closed invariant convex set would give non-zero
$x$, $x^*$ and $C\ge0$ with $(-1)^nb_n\le C\rho^{-n}\le C$ for all $n$.
By Lemma~\ref{lem:poisson}(b), $F_{x,x^*}$ is bounded on the half-line
$\{t\,w/|w|:t\ge0\}$ of $\RR$, contrary to Theorem~\ref{thm:B}.
\end{proof}

\subsection{Orbit hulls on the unit circle}

The argument of Corollaries~\ref{cor:B1} and~\ref{cor:B2} does not need
the lattice of $T$ to be trivial. Without this assumption it determines
the closed convex hulls of the orbits. For $\lambda\in\CC$ with
$|\lambda|=1$ let
\[
 D_\lambda=\overline{\conv}\,\{\lambda^n:n\ge0\}\subset\CC .
\]
If $\lambda=e^{i\theta}$ with $\theta/\pi$ irrational, then $D_\lambda$ is
the closed unit disc; if $\lambda$ is a root of unity, $D_\lambda$ is the
convex polygon with vertices $\lambda^n$; and $D_{-1}=[-1,1]$.

\begin{theorem}[Orbit hulls on the unit circle]\label{thm:hull}
Let $T\in\BB(X)$ belong to $\SA(X)$ or satisfy \eqref{eq:star}, and let
$w\in\FF\setminus\{0\}$. Let $\lambda\in\CC\setminus\RR$ with
$|\lambda|=1$ if $\FF=\CC$, and let $\lambda=-1$ if $\FF=\RR$. Put
$S=\lambda(I+wT)$ and, for $x\in X$, let $Y_x$ be the closed linear
span of $\{T^kx:k\ge1\}$ over $\FF$. Then
\begin{equation}\label{eq:hull}
 \overline{\conv}\,\{S^nx:n\ge0\}=D_\lambda x+Y_x\qquad(x\in X).
\end{equation}
Moreover, in the operator norm of $\BB(X)$,
\[
 \overline{\conv}\,\{S^n:n\ge0\}
 =D_\lambda I+\overline{\operatorname{span}}_\FF\{T^k:k\ge1\}.
\]
\end{theorem}

\begin{proof}
The set $D_\lambda x$ is compact and $Y_x$ is a closed subspace, so the
right-hand side $R_x$ of \eqref{eq:hull} is closed and convex. By the
binomial formula,
$S^nx=\lambda^nx+\sum_{k=1}^n\binom nk\lambda^nw^kT^kx\in\lambda^nx+Y_x$.
Hence the left-hand side is contained in $R_x$. Suppose that some
$v=cx+y$, with $c\in D_\lambda$ and $y\in Y_x$, does not belong to the
left-hand side. By the Hahn--Banach separation theorem there is a
continuous real-linear functional $\varphi$ on $X$ with
$\varphi(v)>M=\sup_n\varphi(S^nx)$. Write $\varphi=\re x^*$ with
$x^*\in X^*$ if $\FF=\CC$, and $\varphi=x^*$ if $\FF=\RR$, and let
$b_n=\ip{(I+wT)^nx}{x^*}$.

If $\FF=\CC$, write $\lambda=e^{i\theta}$ with $\theta\notin\pi\ZZ$.
Then $\re(e^{in\theta}b_n)\le M$ for all $n$, and
Lemma~\ref{lem:poisson}(a), applied to the quasinilpotent operator
$Q=wT$, shows that $t\mapsto\ip{e^{tw T}x}{x^*}$ is bounded on
$[0,\infty)$. If $\FF=\RR$, then $(-1)^nb_n\le M$, and
Lemma~\ref{lem:poisson}(b) gives the same conclusion. In both cases
Proposition~\ref{prop:markov} or~\ref{prop:markov-star}, applied with
$\omega=w/|w|$, gives $\ip{T^kx}{x^*}=0$ for $k\ge1$. Thus $x^*$, and
hence $\varphi$, vanishes on $Y_x$, and
$\varphi(S^nx)=\re(\lambda^n\ip x{x^*})=\varphi(\lambda^nx)$ for all $n$.
The supremum of the continuous real-linear functional
$c'\mapsto\varphi(c'x)$ over $D_\lambda$ equals its supremum over the
points $\lambda^n$. Therefore
$\varphi(v)=\varphi(cx)\le\sup_n\varphi(\lambda^nx)=M$, a contradiction.

For the second assertion, let $L_T$ be the left multiplication
$B\mapsto TB$ on the Banach space $\BB(X)$. Then $L_T^d=L_{T^d}$ and
$\norm{L_B}=\norm B$ for every $B\in\BB(X)$. So $L_T$ satisfies
\eqref{eq:star} if $T$ does, and $L_T\in\SA(\BB(X))$, with the
nilpotent operators $L_{N_j}$, if $T\in\SA(X)$ with the nilpotent
operators $N_j$. Apply \eqref{eq:hull} to $L_T$ and the vector $I$; the
orbit of $I$ under $\lambda(I+wL_T)$ is $\{S^n:n\ge0\}$, and $Y_I$ is
the closed span of $\{T^k:k\ge1\}$.
\end{proof}

If $\dim X\ge2$ and $\Lat(T)$ is trivial, then $T$ is injective and
$Y_x$ is a non-zero closed invariant subspace for every $x\ne0$, so that
$Y_x=X$. Then \eqref{eq:hull} says that the orbit of every non-zero
vector has a dense convex hull; this gives again
Corollaries~\ref{cor:B1} and~\ref{cor:B2} for $|\lambda|=1$ and
$\rho=1$.

\section{Towers with super-decay}\label{sec:towers}

In this section we recall the towers of the coupled-block
construction, following~\cite[Sections~3, 5 and~6]{Exp}
and~\cite[Sections~2 and~3]{Badea}, and we state precisely which of
their properties we use. We then show that the limit operators of
towers satisfying (T6) belong to $\SA(H)$, and we prove
Theorem~\ref{thm:C}.

\subsection{Blocks and slots}

A \emph{block} is a pair $(K,t)$, where $K$ is a complex Hilbert space
of finite dimension $d\ge1$ and $t$ is a nilpotent operator on $K$
with a cyclic vector $e$. Then $e,te,\dots,t^{d-1}e$ is a basis of
$K$, so that $t^d=0$, the operators $I,t,\dots,t^{d-1}$ are linearly
independent, and the minimal polynomial of $t$ is $z^d$. The block is
\emph{real} if $K=K_\RR\oplus iK_\RR$ for a real Hilbert space
$K_\RR$, the \emph{real subspace}, and $t$ maps $K_\RR$ into itself.
We put
\[
 \II(t)=\{t^2p(t):p\in\CC[z]\},\qquad
 \II_1(t)=\{A\in\II(t):\norm A\le1\}.
\]
Every $A\in\II(t)$ is $A=q_A(t)$ for a unique polynomial
$q_A(z)=\sum_{j=2}^{d-1}a_jz^j$, and
\[
 L(t)=\max\Bigl\{1,\ \sup_{A\in\II_1(t)}\sum_{j=2}^{d-1}j\,|a_j|\Bigr\}
\]
is finite, because $\II(t)$ is finite-dimensional.

Let $D\ge3$. The orthogonal sum $K^D$ of $D$ copies of $K$ consists of
the vectors $v=(v_0,\dots,v_{D-1})$ with $v_s\in K$; the $s$th copy is
\emph{slot}~$s$. For $b\in K$ we write $[b]_s$ for the vector with $b$
in slot $s$ and $0$ elsewhere. For $A\in\BB(K)$ the operator
$A\otimes I_D$ acts as $A$ in every slot. Let $\iota_-b=[b]_0$ and
$\iota_+b=[b]_{D-1}$, let $E_\pm=\iota_\pm\iota_\pm^*$ be the
orthogonal projections onto the first and the last slot, and put
\[
 \iota=\tfrac1{\sqrt2}(\iota_-+\iota_+),\qquad
 V_\pm=\sqrt2\,\iota_\pm^*,\qquad
 A_-\oplus0\oplus\cdots\oplus0\oplus A_+
 =\iota_-A_-\iota_-^*+\iota_+A_+\iota_+^*
\]
for $A_\pm\in\BB(K)$. Thus $\iota\colon K\to K^D$ is an isometry with
$(A\otimes I_D)\iota=\iota A$, and $V_\pm\iota=I_K$.

\subsection{Towers and the limit operator}

\begin{definition}[{\cite[Definition~6.1]{Exp}}]\label{def:tower}
A \emph{tower} consists of blocks $(K_n,t_n)$, $n\ge0$, with
$\norm{t_n}\le1$, of integers $D_n\ge3$ with $K_n=K_{n-1}^{D_n}$ for
$n\ge1$, and of positive numbers $\tau_n,\mu_n,\Gamma_n$, $n\ge1$. In
the following conditions the maps $V_n^\pm$ and the operators
$A_-\oplus0\oplus\cdots\oplus0\oplus A_+$ refer to the $D_n$ slots of
$K_n$. For every $n\ge1$:
\begin{enumerate}[label=\textup{(T\arabic*)},leftmargin=3.2em]
\item \emph{Near.} $\norm{t_n-t_{n-1}\otimes I_{D_n}}\le\tau_n$, and
 $\tau_{n+1}\le\tau_n/2$.
\item \emph{Reach.} If $v,w\in K_n$ satisfy $\norm v,\norm w\le2$ and
 $\norm{V_n^-v},\norm{V_n^+w}\ge\frac12$, then
 $\re\ip{Av}w\ge\mu_n$ for some $A\in\II_1(t_n)$.
\item \emph{Split.} For all $A_-,A_+\in\II_1(t_{n-1})$ there is
 $A\in\II_1(t_n)$ with
 $\norm{A-(A_-\oplus0\oplus\cdots\oplus0\oplus A_+)}\le\Gamma_n$.
\item \emph{Schedule.} $2L(t_n)\tau_{n+1}\le\Gamma_{n+1}$ and
 $\sum_{m>n}\Gamma_m\le\mu_n/4$.
\end{enumerate}
The tower is \emph{fast} if, with $d_n=\dim K_n$,
\begin{enumerate}[label=\textup{(T\arabic*)},leftmargin=3.2em,start=5]
\item \emph{Decay.} $2d_n\tau_{n+1}\le2^{-nd_n}$ for every $n\ge0$.
\end{enumerate}
The tower is \emph{real} if all its blocks are real and
$K_{n,\RR}=K_{n-1,\RR}^{D_n}$ for $n\ge1$. The vectors and operators in
\textup{(T2)} and \textup{(T3)} are complex also in a real tower.
\end{definition}

Here $\tau_n$ bounds the perturbation made at level $n$, $\mu_n$ is a
\emph{Reach constant} of the block $(K_n,t_n)$, and $\Gamma_n$ bounds
the error of Split at level $n$. Since $\dim K_0\ge1$ and $D_n\ge3$,
we have $d_n=d_0D_1\cdots D_n\ge3^n$. Besides (T5), we use the
condition (T6) of Section~\ref{sec:intro}:
\begin{enumerate}[label=\textup{(T6)},leftmargin=3.2em]
\item \emph{Super-decay.} $\tau_{n+1}\le\exp(-2n\,d_n^{\,2})$ for every
 $n\ge1$.
\end{enumerate}

\emph{The limit space.} The maps $\iota$ of the slots of $K_n$ give
isometries $K_{n-1}\to K_n$, and we identify $K_{n-1}$ with its image.
The limit space $H$ is the completion of $\bigcup_nK_n$; it is a
separable infinite-dimensional complex Hilbert space. In a real tower
the closure $H_\RR$ of $\bigcup_nK_{n,\RR}$ is a real Hilbert space,
and $H=H_\RR\oplus iH_\RR$.

\emph{Amplification.} For $A\in\BB(K_n)$ the operators
$A\otimes I_{D_{n+1}}\otimes\cdots\otimes I_{D_m}$ on $K_m$, $m\ge n$,
are compatible with the inclusions and define an operator $\widehat A$
on $H$, the \emph{amplification} of $A$. The map $A\mapsto\widehat A$
is a unital isometric $*$-homomorphism of $\BB(K_n)$ into $\BB(H)$,
and $\widehat{A\otimes I_{D_{n+1}}}=\widehat A$. In a real tower,
$\widehat A$ maps $H_\RR$ into itself if $A$ maps $K_{n,\RR}$ into
itself. See~\cite[Section~6]{Exp} and~\cite[Section~2]{Badea}.

\emph{The limit operator.} By (T1),
$\norm{\widehat t_{n+1}-\widehat t_n}
=\norm{t_{n+1}-t_n\otimes I_{D_{n+1}}}\le\tau_{n+1}$, and
$\sum_{m>n}\tau_m\le2\tau_{n+1}$. Hence the operators $\widehat t_n$
converge in norm to an operator $T$ on $H$, the \emph{limit operator},
and
\begin{equation}\label{eq:T-tail}
 \norm T\le1,\qquad\norm{\widehat t_n}\le1,\qquad
 \widehat t_n^{\,d_n}=0,\qquad
 \norm{T-\widehat t_n}\le2\tau_{n+1}\qquad(n\ge0).
\end{equation}
In a real tower, $T$ maps $H_\RR$ into itself, and $T=(T_\RR)_\CC$.

\begin{theorem}[The tower theorem {\cite[Theorems~7.3 and~8.3]{Exp}},
{\cite[Lemma~2.3]{Badea}}]\label{thm:tower}
Let $T$ be the limit operator of a tower. Then
$\Lat(T)=\{\{0\},H\}$. If the tower is fast, then $T$ is
quasinilpotent.
\end{theorem}

The first assertion uses only (T1)--(T4). The second follows at once
from~\eqref{eq:T-tail}: as $T$ and $\widehat t_n$ are contractions and
$\widehat t_n^{\,d_n}=0$,
\[
 \norm{T^{d_n}}=\norm{T^{d_n}-\widehat t_n^{\,d_n}}
 \le d_n\norm{T-\widehat t_n}\le2d_n\tau_{n+1}\le2^{-nd_n}
\]
by (T5), so that $r(T)\le\norm{T^{d_n}}^{1/d_n}\le2^{-n}$ for every
$n$. We shall use the stronger condition (T6), which gives
super-fast nilpotent approximation (Proposition~\ref{prop:tower-SA}).

\subsection{The step and the order of choices}

Towers are constructed inductively by the following perturbation step.
We state the properties which we use; in~\cite{Exp} they are contained
in Proposition~5.1 and in Step~1 of its proof, and in~\cite{Badea} in
Proposition~3.2 and its proof.

\begin{proposition}[The step]\label{prop:step}
Let $(K,t)$ be a block of size $d$, let $L=L(t)$, and let
$0<\tau\le1-\norm t$. There are an integer $D\ge2d+1$ and an operator
$R$ on $K^D$ with the following property. For every $\varepsilon>0$
with $\varepsilon\norm R\le\tau$, the pair $(K^D,S_\varepsilon)$, where
\[
 S_\varepsilon=t\otimes I_D+\varepsilon R ,
\]
is a block of size $dD$, and there is a number
$\mu=\mu(\varepsilon)>0$ such that
\begin{enumerate}[label=\textup{(\alph*)}]
\item \emph{Near.} $\norm{S_\varepsilon-t\otimes I_D}\le\tau$, and
 $\norm{S_\varepsilon}\le1$;
\item \emph{Reach.} if $v,w\in K^D$ satisfy $\norm v,\norm w\le2$ and
 $\norm{V_-v},\norm{V_+w}\ge\frac12$, then $\re\ip{Av}w\ge\mu$ for
 some $A\in\II_1(S_\varepsilon)$;
\item \emph{Split.} for all $A_-,A_+\in\II_1(t)$ there is
 $G\in\II_1(S_\varepsilon)$ with
 $\norm{G-(A_-\oplus0\oplus\cdots\oplus0\oplus A_+)}\le c_{\mathrm{step}}L\tau$,
\end{enumerate}
where $c_{\mathrm{step}}=18$ for the step of~\cite{Exp}
(see~\cite[Proposition~5.1(c) and Remark~5.11]{Exp}) and
$c_{\mathrm{step}}=7$ for the real
companion step of~\cite{Badea}. In the real companion step, if
$(K,t)$ is a real block, then so is $(K^D,S_\varepsilon)$, with real
subspace $K_\RR^D$.
\end{proposition}

The integer $D$, the operator $R$ and the bound $c_{\mathrm{step}}L\tau$ in (c) do not
depend on $\varepsilon$; only the block $S_\varepsilon$ and the Reach
constant $\mu(\varepsilon)$ do. The value of $c_{\mathrm{step}}$ plays
no role: we use only $c_{\mathrm{step}}\ge2$. The explicit form of $R$ is not needed
here; see~\cite[Section~5]{Exp} and~\cite[Section~3]{Badea}.

\begin{lemma}[Construction of towers]\label{lem:construction}
Let $(K_0,t_0)$ be a block with $\norm{t_0}<1$. For every $n\ge0$ let
a positive number $b_n$ be given, which depends only on the blocks
$(K_m,t_m)$ and the numbers $\tau_m,\mu_m,\Gamma_m$ with $m\le n$.
Then there is a tower with initial block $(K_0,t_0)$ such that for
every $n\ge0$:
\begin{enumerate}[label=\textup{(\roman*)}]
\item $\tau_{n+1}\le b_n$;
\item $(K_{n+1},t_{n+1})=(K_n^{D},S_\varepsilon)$, where $D$ and
 $S_\varepsilon$ are given by Proposition~\textup{\ref{prop:step}},
 applied to $(K_n,t_n)$ with $\tau=\tau_{n+1}$ and some admissible
 $\varepsilon=\varepsilon_{n+1}$;
\item $\Gamma_{n+1}=c_{\mathrm{step}}L(t_n)\tau_{n+1}$.
\end{enumerate}
If $(K_0,t_0)$ is
real and the real companion step is used, the tower is real. In
particular, there are towers satisfying \textup{(T5)} and
\textup{(T6)}, real or not.
\end{lemma}

\begin{proof}
This is the construction of~\cite[Proposition~6.2]{Exp}
and~\cite[Proposition~3.3]{Badea}; the latter already allows
prescribed upper bounds $b_n$ of this kind. We recall the construction
in order to make the order of the choices explicit. Suppose
that the tower has been constructed up to level $n\ge0$, with
$\norm{t_n}\le\norm{t_0}+\tau_1+\cdots+\tau_n$. Choose $\tau_{n+1}>0$
such that
\begin{gather*}
 \tau_{n+1}\le b_n;\qquad
 \tau_1\le\tfrac12(1-\norm{t_0})\ \text{if }n=0,\qquad
 \tau_{n+1}\le\tfrac12\tau_n\ \text{if }n\ge1;\\
 c_{\mathrm{step}}L(t_n)\tau_{n+1}\le2^{-n-3}\min_{1\le m\le n}\mu_m\ \text{if }n\ge1.
\end{gather*}
These are finitely many positive upper bounds, which depend only on
the tower up to level $n$. Then
$\norm{t_n}+\tau_{n+1}\le\norm{t_0}+2\tau_1\le1$, so
Proposition~\ref{prop:step} applies to $(K_n,t_n)$ with
$\tau=\tau_{n+1}$. It gives $D_{n+1}=D$ and $R$. Now choose any
$\varepsilon_{n+1}>0$ with $\varepsilon_{n+1}\norm R\le\tau_{n+1}$, and
put
\[
 K_{n+1}=K_n^{D_{n+1}},\qquad t_{n+1}=S_{\varepsilon_{n+1}},\qquad
 \mu_{n+1}=\mu(\varepsilon_{n+1}),\qquad
 \Gamma_{n+1}=c_{\mathrm{step}}L(t_n)\tau_{n+1}.
\]
Then $\norm{t_{n+1}}\le\norm{t_n}+\tau_{n+1}$, which continues the
induction. Conditions (T1), (T2) and (T3) at level $n+1$ follow from
Proposition~\ref{prop:step}; note that $\Gamma_{n+1}$ does not depend
on $\varepsilon_{n+1}$. The first half of (T4) holds because
$c_{\mathrm{step}}\ge2$.
For the second half, let $m>n\ge1$; the bound chosen at stage $m-1\ge
n$ gives $\Gamma_m=c_{\mathrm{step}}L(t_{m-1})\tau_m\le2^{-m-2}\mu_n$, and so
$\sum_{m>n}\Gamma_m\le2^{-n-2}\mu_n\le\mu_n/4$.

The quantities which depend on $\varepsilon_{n+1}$, namely $t_{n+1}$,
the Reach constant $\mu_{n+1}$ and the coefficient bound $L(t_{n+1})$,
enter only into the bounds for $\tau_{n+2},\tau_{n+3},\dots$, which are
chosen afterwards; this is the order of choices
of~\cite[Remark~6.3]{Exp}. In particular, it does no harm that
$L(t_{n+1})$ may be very large when $\varepsilon_{n+1}$ is small. For the last assertion
take $b_0=1/(2d_0)$ and
$b_n=\min\{2^{-nd_n}/(2d_n),\exp(-2n\,d_n^{\,2})\}$ for $n\ge1$.
\end{proof}

\subsection{Super-fast approximation}

\begin{proposition}\label{prop:tower-SA}
Let $T$ be the limit operator of a tower satisfying \textup{(T6)}.
Then $T\in\SA(H)$, with $N_n=\widehat t_n$, $M=1$ and
$\ell_n=n\,d_n^{\,2}$ $(n\ge1)$. Hence $T$ is quasinilpotent, and
$\Lat(T)=\{\{0\},H\}$. If the tower is real, then
$T_\RR\in\SA(H_\RR)$, with $N_n=\widehat t_n|_{H_\RR}$, and
$T_\RR\in\Qtriv(H_\RR)$.
\end{proposition}

\begin{proof}
By~\eqref{eq:T-tail} and (T6),
\[
 \ell_ne^{\ell_n}\norm{T-\widehat t_n}
 \le2n\,d_n^{\,2}\,e^{nd_n^2}e^{-2nd_n^2}
 =2n\,d_n^{\,2}\,e^{-nd_n^2}\le\frac2e<1
 \qquad(n\ge1),
\]
and $\ell_n/d_n^{\,2}=n\to\infty$; also $\norm T\le1$,
$\norm{\widehat t_n}\le1$ and $\widehat t_n^{\,d_n}=0$. So
$T\in\SA(H)$, and $T$ is quasinilpotent by
Lemma~\ref{lem:SA-qn}(b). The lattice of $T$ is trivial by
Theorem~\ref{thm:tower}. In a real tower the operators $\widehat t_n$
and $T$ map $H_\RR$ into itself, and restriction to $H_\RR$ does not
increase norms; so the same estimates hold for the restrictions, and
$T_\RR\in\SA(H_\RR)$. Since $(T_\RR)_\CC=T$, the operator $T_\RR$ is
quasinilpotent and $\Lat((T_\RR)_\CC)$ is trivial; that is,
$T_\RR\in\Qtriv(H_\RR)$.
\end{proof}

Condition (T6) implies (T5) for $n\ge1$: since $\ln(2d)<d$ for
$d\ge1$, we have $\ln(2d_n)+nd_n\ln2<2n\,d_n^{\,2}$, that is,
$2d_n\exp(-2n\,d_n^{\,2})<2^{-nd_n}$. The case $n=0$ of (T5) plays no
role in quasinilpotence, so (T5) need not be assumed separately in
Theorem~\ref{thm:C}.

\subsection{Proof of Theorem~\ref{thm:C}}

\begin{proof}[Proof of Theorem~\textup{\ref{thm:C}}]
(a) By Proposition~\ref{prop:tower-SA}, $T\in\SA(H)$ and
$\Lat(T)=\{\{0\},H\}$. As $\dim H\ge2$ and $H$ is reflexive,
Corollary~\ref{cor:B1} applies.

(b) By Proposition~\ref{prop:tower-SA},
$T_\RR\in\SA(H_\RR)\cap\Qtriv(H_\RR)$. The lattice of $T_\RR$ is
trivial, because the complexification of a closed invariant subspace
of $T_\RR$ is a closed invariant subspace of $T$. So the first
assertion follows from Corollary~\ref{cor:B2}. For the second, let
$w\in\RR\setminus\{0\}$. If $\lambda\notin\RR$ and $|\lambda|\ge1$,
apply~(a). If $|\lambda|<1$, then $r(\lambda(I+wT))=|\lambda|<1$, and
Lemma~\ref{lem:necessary}(b) applies. If $\lambda\in\RR$, then
$\lambda(I+wT)$ maps the real Hilbert space $H_\RR$ into itself, since
$T$ does and $\lambda,w$ are real; then $H_\RR$ is a non-trivial
closed invariant convex set (Remark~\ref{rem:realification}).
\end{proof}

\begin{remark}[Operators near an amplified nilpotent matrix]\label{rem:near}
Operators to which Theorem~\ref{thm:B} applies can also be obtained
directly from the statement of~\cite[Theorem~A]{Badea}. Let $N$ be a
nilpotent operator on a non-zero finite-dimensional Hilbert space $K$
over $\FF$, let $\delta>0$, and let $(a_k)_{k\ge1}$ be a sequence of
positive numbers. By~\cite[Theorem~A]{Badea} there are an operator
$T\in\Qtriv(K\otimes\ell^2(\NN,\FF))$ with $\norm{T-N\otimes I}<\delta$
and a strictly increasing sequence of integers $d_n$ with
$\norm{T^{d_n}}\le a_{d_n}$ for every $n$. For $a_k=e^{-k^2}$ we obtain
$d_n^{\,2}\norm{T^{d_n}}^{1/d_n}\le d_n^{\,2}e^{-d_n}\to0$, so that $T$
satisfies \eqref{eq:star}. As $T\in\Qtriv$, the lattices of $T$ and of
$T_\CC$ are trivial, and $T_\CC$ satisfies \eqref{eq:star} as well,
because $\norm{T_\CC^{\,d}}=\norm{T^d}$. Hence Corollaries~\ref{cor:B1}
and~\ref{cor:B2} apply. If $\FF=\CC$, the operator $\lambda(I+wT)$ has
no non-trivial closed invariant convex set for all
$\lambda\in\CC\setminus\RR$ with $|\lambda|\ge1$ and all $w\ne0$. If
$\FF=\RR$, the same holds for $-\rho(I+wT)$ with $\rho\ge1$ and
$w\in\RR\setminus\{0\}$, and for $\lambda(I+wT_\CC)$ with
$\lambda\in\CC\setminus\RR$, $|\lambda|\ge1$ and $w\in\CC\setminus\{0\}$;
moreover, as in Theorem~\ref{thm:C}(b), for real $w\ne0$ the operator
$\lambda(I+wT_\CC)$ has no non-trivial closed invariant convex set if
and only if $\lambda\notin\RR$ and $|\lambda|\ge1$.
\end{remark}

\section{Weakly closed invariant sets and real scalars}\label{sec:beyond}

\subsection{Weakly closed invariant sets}

Let $Q$ be a quasinilpotent operator with trivial lattice. Then $Q$
itself is as far from the fourth property of Section~\ref{sec:intro} as
possible: $Q^nx\to0$ for every
$x$, so the closure of the orbit of $x\ne0$ is the compact countable
set $\{0\}\cup\{Q^nx:n\ge0\}$, although its closed linear span is the
whole space. The operators of Corollary~\ref{cor:B1} and
Theorem~\ref{thm:C} lie between the second and the fourth property. To compare them with the third one,
let $H\ne\{0\}$ be a complex Hilbert space and $S\in\BB(H)$, and
recall from Lemma~\ref{lem:convex-basic} that $S\in\Ctriv(H)$ if and
only if every non-zero orbit of $S$ meets every \emph{open real
half-space} $\{u\in H:\re\ip uy>c\}$, where $y\ne0$ and $c\in\RR$. For
$m\ge1$ we say that $S$ has \emph{property $(R_m)$} if every non-zero
orbit of $S$ meets every non-empty intersection of $m$ open real
half-spaces.

\begin{lemma}
Let $H\ne\{0\}$ be a complex Hilbert space and $S\in\BB(H)$.
\begin{enumerate}[label=\textup{(\alph*)}]
\item $S$ has $(R_1)$ if and only if $S\in\Ctriv(H)$.
\item $S$ has $(R_m)$ for every $m$ if and only if every non-zero
 vector is weakly hypercyclic for $S$, that is, if and only if $S$ has
 no non-trivial weakly closed invariant set.
\end{enumerate}
\end{lemma}

\begin{proof}
(a) is Lemma~\ref{lem:convex-basic}(iii). (b) Every finite
intersection of open half-spaces is weakly open. Conversely, every
non-empty weakly open set contains a set
$\{u:|\re\ip{u-u_0}{y_j}|<\varepsilon,\ |\im\ip{u-u_0}{y_j}|<\varepsilon,
\ j\le m\}$, where we may assume that $y_j\ne0$ for all $j$, since the
conditions with $y_j=0$ are void (if no condition remains, the set is
$H$). This set is an intersection of $4m$ open half-spaces, because
$\im\ip uy=\re\ip u{iy}$. (On a real Hilbert space one obtains $2m$
half-spaces.) So $(R_m)$ for all $m$ means that every
non-zero orbit is weakly dense. Since $S$ is weakly continuous, the
weak closure of an orbit is a weakly closed invariant set, and the
last equivalence follows as in Lemma~\ref{lem:convex-basic}.
\end{proof}

For operators which come from a real structure there is a simple
obstruction to the third property.

\begin{proposition}[Real structures]\label{prop:real-forms}
Let $H=H_\RR\oplus iH_\RR$ be the complexification of a real Hilbert
space $H_\RR$ of dimension at least two, and let $B$ be an operator on
$H$ which maps $H_\RR$ into itself. The set
\[
 E=\{cu:\ c\in\CC,\ u\in H_\RR\}
\]
is weakly closed, it is different from $\emptyset$, $\{0\}$ and $H$,
and it is invariant under $cB$ for every $c\in\CC$. There are three
open real half-spaces whose intersection is non-empty and does not
meet $E$. Consequently $cB$ does not have $(R_3)$, and not every
non-zero vector is weakly hypercyclic for $cB$.
\end{proposition}

\begin{proof}
Invariance is clear: $cB(c'u)=(cc')Bu$ with $Bu\in H_\RR$. Write
$v=p+iq$ with $p,q\in H_\RR$. Then $v\in E$ if and only if $p$ and $q$
are linearly dependent over $\RR$, that is, if and only if
\[
 \ip qb\ip p{b'}-\ip pb\ip q{b'}=0\qquad\text{for all }b,b'\in H_\RR .
\]
For $b\in H_\RR$ we have $\ip pb=\re\ip vb$ and $\ip qb=\im\ip vb$,
which are weakly continuous functions of $v$. So $E$ is weakly closed.
It contains $H_\RR\ne\{0\}$, and it is not $H$: since
$\dim H_\RR\ge2$, there are orthonormal vectors $a,b\in H_\RR$, and
$a+ib\notin E$.

For $v=p+iq$ put
\[
 X(v)=\ip pa,\quad Y(v)=\ip qb,\quad U(v)=\ip pb,\quad V(v)=\ip qa,
 \quad Z=\tfrac12(U+V).
\]
These are real-linear functionals of the form $v\mapsto\re\ip vy$,
since $\ip pa=\re\ip va$, $\ip qb=\im\ip vb=\re\ip v{ib}$, and so on;
the same holds for $X-Z$, $Y-Z$ and $Z$, which do not vanish
identically. If $v\in E$, then $p$ and $q$ are linearly dependent, so
$XY-UV=0$, and hence $XY=UV\le Z^2$. (This holds for arbitrary
$a,b\in H_\RR$; orthonormality is used only to exhibit a point of the
intersection below.) The three open real half-spaces
\[
 X-Z>0,\qquad Y-Z>0,\qquad Z>0
\]
have a non-empty intersection: it contains $v=2a+b+i(a+2b)$, for which
$X=Y=2$ and $U=V=Z=1$. On this intersection $X>Z>0$ and $Y>Z>0$, so
$XY>Z^2$, and $v\notin E$. Any $x\in E\setminus\{0\}$ has its orbit in
$E$, and this orbit misses the intersection.
\end{proof}

Three is the least number of half-spaces with this property.

\begin{proposition}[Two half-spaces]\label{prop:R2}
Let $H$, $H_\RR$ and $E$ be as in
Proposition~\textup{\ref{prop:real-forms}}. Then $E$ meets every
non-empty intersection $W_1\cap W_2$ of two open real half-spaces
$W_k=\{v\in H:\re\ip v{y_k}>c_k\}$, where $y_k\ne0$ and $c_k\in\RR$.
\end{proposition}

\begin{proof}
Let $L\colon H\to\RR^2$ be the real-linear map
$L(v)=(\re\ip v{y_1},\re\ip v{y_2})$. Then $W_1\cap W_2=L^{-1}(G)$ with
$G=\{(s,t):s>c_1,\ t>c_2\}$, so it suffices to show that $L(E)=L(H)$.
Since $H=H_\RR+iH_\RR$, we have $L(H)=L(H_\RR)+L(iH_\RR)$. If
$L(H_\RR)=L(H)$ or $L(iH_\RR)=L(H)$, we are done, because $H_\RR$ and
$iH_\RR$ are contained in $E$. Otherwise $L(H_\RR)$ and $L(iH_\RR)$
are proper subspaces of $L(H)$ whose sum is $L(H)$; hence
$L(H)=\RR^2$, and $L(H_\RR)$ and $L(iH_\RR)$ are two distinct lines.
The kernels of the real-linear maps $u\mapsto L(u)$ and $u\mapsto L(iu)$
on $H_\RR$ are proper subspaces, and a real vector space is not the
union of two proper subspaces. So there is $u\in H_\RR$ with $L(u)\ne0$
and $L(iu)\ne0$. These vectors lie on the two distinct lines, so they
are linearly independent, and $L(\CC u)=\RR^2$. Since $\CC u\subset E$,
we obtain $L(E)=L(H)$.
\end{proof}

Thus the set $E$ gives no obstruction to $(R_2)$. For particular
operators there are other obstructions.

\begin{proposition}[Obstructions to $(R_2)$]\label{prop:R2-obstr}
Let $H$ be a complex Hilbert space, $H\ne\{0\}$.
\begin{enumerate}[label=\textup{(\alph*)}]
\item Let $H=H_\RR\oplus iH_\RR$ and let $B$ be an operator on $H$ which
 maps $H_\RR$ into itself. If $\lambda\ne0$ and $\lambda/|\lambda|$ is
 a root of unity, then $\lambda B$ does not have $(R_2)$.
\item Let $S$ be an invertible operator on $H$ with $r(S^{-1})<1$. Then
 for every $x\ne0$ there are $y\in H$ and $\delta>0$ such that
 $|\re\ip{S^nx}y|\ge\delta$ for all $n\ge0$. In particular, $S$ does not
 have $(R_2)$.
\end{enumerate}
\end{proposition}

\begin{proof}
(a) Let $x,a\in H_\RR$ be non-zero. Then
$\ip{(\lambda B)^nx}a=\lambda^n\ip{B^nx}a$ lies on the line
$\lambda^n\RR$, and there are only finitely many such lines. Choose an
open sector $\Sigma=\{re^{i\phi}:r>0,\ \phi_1<\phi<\phi_2\}$ with
$0<\phi_2-\phi_1<\pi$ which does not meet them. It is the intersection
of two open half-planes bounded by lines through $0$, so
$W=\{v\in H:\ip va\in\Sigma\}$ is the intersection of two open real
half-spaces; note that $\re(\overline\eta\ip va)=\re\ip v{\eta a}$ for
$\eta\in\CC$. The set $W$ is non-empty, because $v\mapsto\ip va$ maps
$H$ onto $\CC$, and the orbit of $x$ does not meet $W$.

(b) Put $u_n=S^nx$. Then $\norm{u_n}\ge\norm x/\norm{S^{-n}}$, and
$\norm{S^{-n}}$ tends to $0$ geometrically, by the spectral radius
formula; so $a_n=\norm{u_n}^{-1/2}$ satisfies $\sum_na_n<\infty$. Let
$(\xi_n)_{n\ge0}$ be independent random variables, uniformly
distributed in $[-1,1]$, and put
\[
 y=\sum_{n\ge0}a_n\xi_n\frac{u_n}{\norm{u_n}} ;
\]
the series converges absolutely. Fix $n$, and condition on the
variables $\xi_k$ with $k\ne n$. Then $\re\ip{u_n}y=\beta+\xi_n/a_n$,
where $\beta$ is fixed, because
$a_n\norm{u_n}=\norm{u_n}^{1/2}=1/a_n$. So the conditional probability of
$|\re\ip{u_n}y|<\delta$ is at most $\delta a_n$, and so is the
probability itself. Choose $\delta>0$ with $\delta\sum_na_n<1$. With
positive probability, $|\re\ip{u_n}y|\ge\delta$ for all $n$; fix such
a $y$. The orbit of $x$ misses the open strip
$\{v:|\re\ip vy|<\delta\}$, which is a non-empty intersection of two
open real half-spaces.
\end{proof}

Part (b) is a quantitative form, for a single strip, of the lemma of
Dilworth and Troitsky~\cite[Lemma~1]{DT03}: a sequence whose norms grow
geometrically does not have $0$ in its weak closure.

For real towers and real $w$, the operators $\lambda(I+wT)$ of
Theorem~\ref{thm:C}(a), with $\lambda\notin\RR$ and $|\lambda|\ge1$,
therefore satisfy $(R_1)$ but not $(R_3)$; they have a non-trivial
weakly closed invariant set. By Proposition~\ref{prop:R2-obstr}, they do
not have $(R_2)$ when $|\lambda|>1$, or when $\lambda$ is a root of
unity. We do not know whether they have $(R_2)$ when $|\lambda|=1$ and
$\lambda$ is not a root of unity; Proposition~\ref{prop:R2} shows that
the set $E$ does not decide this question.

\subsection{Real scalars and positivity}\label{sec:real-scalars}

For $\lambda=1$ the operators $I+wT$ are not covered by
Corollary~\ref{cor:B1}. By Remark~\ref{rem:pringsheim}, a bound
$\re\ip{(I+T)^nx}y\le C$ only gives $\re F_{x,y}\le C$ on
$[0,\infty)$. One-sided bounds do not control Taylor coefficients: for
$A>0$ the polynomial $p(t)=C-(1-At)^2$ satisfies $p\le C$ on
$[0,\infty)$ and $p(0)=C-1$, while $p'(0)=2A$ is as large as we
please. Markov's inequality needs a two-sided bound. There are
also genuine obstructions. If $T$ leaves invariant a closed convex
cone other than $\{0\}$ and $H$ (for instance, the cone of vectors with
non-negative coordinates, if $T$ has a matrix with non-negative
entries with respect to some orthonormal basis), then that cone is a
non-trivial closed invariant convex set for $I+T$. If $T$ is the
complexification of a real operator, then $\lambda(I+wT)$ leaves
$H_\RR$ invariant for all real $\lambda$ and $w$
(Theorem~\ref{thm:C}(b)).

More generally, Remark~\ref{rem:realification} shows that for an
operator $T$ on a complex space $X$ and real numbers $\lambda$ and $w$,
the operator $\lambda(I+wT)$ has no non-trivial closed invariant convex
set if and only if its realification $\lambda(I+wT_\rl)$ has none; in
particular $T_\rl$ must have trivial lattice. The following complement
to Theorem~\ref{thm:C}(b) shows that this condition suffices for
$\lambda\le-1$ if, in addition, $T\in\SA(X)$.

\begin{proposition}\label{prop:negative}
Let $H$ be a complex Hilbert space of dimension at least two, and let
$T\in\SA(H)$ satisfy $\Lat(T_\rl)=\{\{0\},H\}$. Then $T$ is
quasinilpotent, $\Lat(T)=\{\{0\},H\}$, and for every
$w\in\RR\setminus\{0\}$ the operator $\lambda(I+wT)$ has no
non-trivial closed invariant convex set whenever $|\lambda|\ge1$ and
$\lambda\notin[1,\infty)$, and has one whenever $|\lambda|<1$.
\end{proposition}

\begin{proof}
Every closed complex subspace is a closed real subspace, so
$\Lat(T)\subset\Lat(T_\rl)$ is trivial, and $T$ is quasinilpotent
by Lemma~\ref{lem:SA-qn}(b). Let $N_j$ be nilpotent operators as in
Definition~\ref{def:SA} for $T$. The operators $(N_j)_\rl$ are
nilpotent, and they have the same norms and the same distances to
$T_\rl$; so $T_\rl\in\SA(H_\rl)$. Let $w\in\RR\setminus\{0\}$. If
$\lambda\notin\RR$ and $|\lambda|\ge1$, Corollary~\ref{cor:B1}
applies. If $\lambda=-\rho$ with $\rho\ge1$,
Corollary~\ref{cor:B2}, applied to $T_\rl$ on the real Banach
space $H_\rl$, shows that $-\rho(I+wT_\rl)$ has no non-trivial closed
invariant convex set; this operator is the realification of
$-\rho(I+wT)$, and Remark~\ref{rem:realification} gives the
assertion. If $|\lambda|<1$, Lemma~\ref{lem:necessary}(b) applies.
\end{proof}

\emph{Existence.} Operators as in Proposition~\ref{prop:negative}
exist. In~\cite[Theorem~B]{Badea} a tower is constructed which starts
from the zero block on $\CC$. Every block is obtained from the
previous one by the phase version of the real companion
step~\cite[Proposition~3.2(e)]{Badea}, with the phase
$\lambda_0=e^{i\pi/4}$, so that
\begin{equation}\label{eq:phase}
 t_{n+1}^{\,d_n}=\lambda_0\varepsilon_{n+1}Y_{n+1},\qquad
 \norm{Y_{n+1}}\le1,\qquad
 \norm{Y_{n+1}-Z_{n+1}}\le2\tau_{n+1}
 \qquad(n\ge0)
\end{equation}
for numbers $\varepsilon_{n+1}>0$ and operators $Y_{n+1}$ on $K_{n+1}$,
where $Z_{n+1}=(t_n\otimes I_{D_{n+1}})(E_+-E_-)$. In this construction
$\tau_{n+1}$ may be chosen below any positive bound which depends only
on the tower up to level $n$~\cite[Proposition~3.3]{Badea}. If we
impose in addition the bounds $\tau_{n+1}\le\exp(-2n\,d_n^{\,2})$ for
$n\ge1$, the tower satisfies (T6), and $T\in\SA(H)$ by
Proposition~\ref{prop:tower-SA}.

The proof of~\cite[Theorem~B]{Badea} shows that the limit operator $T$
of such a tower satisfies $\Lat(T_\rl)=\{\{0\},H\}$. It uses only the
axioms (T1)--(T4), the estimate \eqref{eq:T-tail} and the relations
\eqref{eq:phase}, through the following estimates
(see~\cite[(2.5), (4.2) and (4.3)]{Badea}). Let
\[
 p_n(z)=\varepsilon_{n+1}^{-2}z^{2d_n} .
\]
By \eqref{eq:phase}, $A_n=p_n(t_{n+1})=\lambda_0^2Y_{n+1}^2=iY_{n+1}^2$.
This operator has norm at most one and belongs to $\II(t_{n+1})$, as
$2d_n\ge2$; since $2d_n<d_{n+1}$, its canonical polynomial is $p_n$,
and therefore $2d_n\varepsilon_{n+1}^{-2}\le L(t_{n+1})$. As $T$ and
$\widehat t_{n+1}$ are contractions,
$\norm{T^j-\widehat t_{n+1}^{\,j}}\le j\norm{T-\widehat t_{n+1}}\le
2j\tau_{n+2}$, and (T4) gives
\[
 \norm{p_n(T)-\widehat{A_n}}
 \le2L(t_{n+1})\tau_{n+2}\le\Gamma_{n+2} .
\]
This is why the large factor $\varepsilon_{n+1}^{-2}$ is harmless: it
is absorbed in $L(t_{n+1})$, which is known before $\tau_{n+2}$ is
chosen. Now let $u\in K_n$, regarded as a vector of $K_{n+1}$. Then
$\widehat{A_n}u=iY_{n+1}^2u$ and $Z_{n+1}^2u=t_n^2u=\widehat t_n^{\,2}u$,
because $Z_{n+1}^2=(t_n^2\otimes I_{D_{n+1}})(E_++E_-)$. Moreover
$\norm{Y_{n+1}^2-Z_{n+1}^2}\le4\tau_{n+1}$ and
$\norm{\widehat t_n^{\,2}-T^2}\le2\norm{\widehat t_n-T}\le4\tau_{n+1}$.
Hence
\[
 \norm{(p_n(T)-iT^2)u}\le(\Gamma_{n+2}+8\tau_{n+1})\norm u
 \qquad(u\in K_n).
\]
As the operators $p_n(T)$ are uniformly bounded and $\bigcup_nK_n$ is
dense in $H$, it follows that $p_n(T)\to iT^2$ in the strong operator
topology. The polynomials $p_n$ have real coefficients. So, if $M$ is a
closed real-linear subspace of $H$ which is invariant under $T$, then
$iT^2M\subset M$. If $M\ne\{0\}$ and $x\in M\setminus\{0\}$, then
$T^2x\ne0$, because $T$ is injective, and $T^2x=-i(iT^2x)$ belongs to
$M\cap iM$. The set $M\cap iM$ is a closed complex subspace which is
invariant under $T$; hence it is $H$, and $M=H$.

For such an operator $T$ and real $w\ne0$, the values
$\lambda\in[1,\infty)$ remain undecided by our arguments.

\subsection*{AI use}
Large language models were used to help understand the counterexample to the invariant subspace problem~\cite{CL} and to explore and refine modifications of that 
construction, including some of those presented here. Several of the ideas developed in this paper, including the use of Pringsheim's theorem, Poisson
averages and Markov’s inequality for polynomials, are due to the authors. 
The authors take full responsibility for all statements, proofs, and conclusions in the paper.

\subsection*{Acknowledgements}
The work of the first author was supported by the CDP C2EMPI and
its institutional partners through the project R-CDP-24-004-C2EMPI and
by the EU COST network OC-2025-1-28418.

\end{document}